\documentclass[journal]{IEEEtran}

\usepackage[T1]{fontenc}
\usepackage{amsmath,amssymb,amsthm,mathtools}
\usepackage{booktabs,array}
\usepackage{algorithm}
\usepackage{algorithmic}
\usepackage{cite}
\usepackage{tikz}
\usepackage[hidelinks]{hyperref}
\usetikzlibrary{arrows.meta,positioning,calc,fit}
\allowdisplaybreaks

\newtheorem{theorem}{Theorem}
\newtheorem{lemma}{Lemma}
\newtheorem{proposition}{Proposition}
\newtheorem{corollary}{Corollary}

\theoremstyle{definition}

\newtheorem{problem}{Problem}
\newtheorem{example}{Example}

\theoremstyle{remark}
\newtheorem{remark}{Remark}

\DeclareMathOperator{\rank}{rank}
\DeclareMathOperator{\grank}{grank}
\DeclareMathOperator{\diag}{diag}
\DeclareMathOperator{\im}{im}
\DeclareMathOperator{\supp}{supp}
\DeclareMathOperator{\spanop}{span}

\newcommand{\R}{\mathbb R}
\newcommand{\Q}{\mathbb Q}
\newcommand{\C}{\mathbb C}
\newcommand{\F}{\mathbb F}
\newcommand{\Patt}{\mathcal P}
\newcommand{\Abar}{\bar A}
\newcommand{\Bbar}{\bar B}
\newcommand{\ceil}[1]{\left\lceil #1\right\rceil}
\newcommand{\floor}[1]{\left\lfloor #1\right\rfloor}
\newcommand{\ee}{\mathbf e}

\newcommand{\cT}{\mathcal T}

\title{Minimum Input Design with a Prescribed
Structural Controllability Index}
\author{Yutong~Han, Ranbo~Cheng, and
Yuan~Zhang,~\IEEEmembership{Senior Member,~IEEE}%
\thanks{This work was supported by the National Key Research and
Development Program of China under Grant 2025YFA1018800,
the National Natural Science Foundation of China under
Grant 62373059, and the Beijing Institute of Technology
Research Fund Program for Young Scholars.
(Corresponding author: Yuan Zhang.)}%
\thanks{Yutong Han, Ranbo Cheng, and Yuan Zhang are with
the School of Automation, Beijing Institute of Technology,
Beijing 100081, China
(e-mail: hanyutong0105@163.com;
chengranbo123@163.com;
zhangyuan14@bit.edu.cn).}%
}

\begin{document}
\maketitle

\begin{abstract}
This paper investigates the minimum input design problem for structured linear systems subject to an upper bound on the structural controllability index, which bounds the number of steps required to achieve structural controllability.  The main challenge stems from the lack of an exact graph-theoretic characterization of the structural controllability index.  To circumvent this difficulty, we develop an algebraic approach that combines controllability index assignment, matching-based realization techniques, and direct rank analysis of truncated controllability matrices.  
For unconstrained input structures, by extending the maximum geometric multiplicity characterization for numerical systems to incorporate a controllability index bound, we derive a closed-form expression for the minimum number of inputs, which generalizes the classical maximum-matching-based result when the structural index bound is removed.
We also propose a polynomial-time algorithm that constructs a minimum-input pattern using polynomially many exact rational arithmetic operations. Next, we consider dedicated inputs—where each input actuates at most one state—and show that the problem is solvable in polynomial time when the index bound is one or two, but becomes NP-hard for bounds of three or more. Moreover, we prove that the problem remains NP-hard when the bound scales as $\alpha n$ with the state dimension $n$ for any fixed $\alpha\in(0,1)$. Furthermore, these NP-hardness results hold even when the system digraph is acyclic apart from self-loops at every state vertex.

\end{abstract}

\begin{IEEEkeywords}
Structural controllability, controllability index, input design, dedicated inputs, algebraic method, maximum matching, computational complexity.
\end{IEEEkeywords}

\section{Introduction}\label{sec:intro}
\IEEEPARstart{C}{ontrollability} is a fundamental requirement
in control-system design, ensuring that external inputs can
steer a system from any initial state to any desired state.
For large-scale networked systems, achieving controllability
with a small number of input channels is an important design
objective because of actuation costs and implementation
complexity. In practice, exact system parameters may be
uncertain or unavailable, while the interconnection structure
is often known. Structural controllability addresses this
uncertainty by studying whether the prescribed matrix
patterns admit a controllable numerical realization.
Since Lin's seminal work and its multiinput extensions
\cite{Lin1974,ShieldsPearson1976,GloverSilverman1976},
this framework has supported the analysis and design of
networked control systems
\cite{Liu2011,mousavi2017structural}.

Within this framework, minimum input design has been studied
under different restrictions on the available inputs.
Pequito et al.~\cite{Pequito2015} proved that selecting a
minimum subset of prescribed candidate input columns to
ensure structural controllability is NP-hard.
Several unconstrained structural input/output configuration
problems, however, admit polynomial-time solutions
\cite{pequito2015framework}.
These results show that the admissible input configurations
are essential to the computational complexity of input
design. They also provide a starting point for studying
additional requirements beyond eventual controllability.
One such requirement is to achieve controllability within
a prescribed number of steps. A configuration that minimizes
the number of inputs for eventual controllability need not
satisfy this additional constraint. The required number of
steps is characterized by the controllability index.
By duality, the observability index determines the number
of output samples needed to reconstruct an initial state
when the inputs are known. For a minimal realization, the observability index,
also called the system lag, gives a sufficient
initialization-window length for unique state
reconstruction in noiseless data-enabled predictive
control \cite{Coulson2019}. It also enters
experiment-length bounds for system identification
\cite{Camlibel2025}. These connections motivate input and
output design under explicit index bounds.

Actuator and sensor placement under such bounds has been
studied using cactus-based graph characterizations
\cite{Pequito2017,Dey2021}.
However, Zhang et al.~\cite{Zhang2026} showed that a key
characterization is not necessary in general, even when
every state has a self-loop.
In particular, the converse argument in
\cite[Thm.~3]{Dey2021} invokes this necessity.
This motivates an independent proof of the hardness
result directly from the finite-step rank condition.
This paper studies minimum input design with a prescribed structural controllability index bound.
We consider both freely designed non-dedicated channels,
each of which may act on several states, and dedicated
channels, each acting on one state.
For the former, we determine the exact minimum channel
count under a prescribed index bound.
For the latter, we establish hardness results without
relying on the invalidated graph-theoretic necessity.
The main results are as follows.
\begin{enumerate}
\item For every state pattern
$\Abar\in\{0,*\}^{n\times n}$ and every index bound
$1\le k\le n$, we show that the minimum number of non-dedicated
input channels is
\begin{equation}\label{eq:intromain}
m_{\rm nd}(\Abar,k)
=\max\left\{n-\grank(\Abar),\ceil{\frac nk}\right\},
\end{equation}
where $\grank(\Abar)$ is the maximum rank of its
numerical realizations. This generalizes the classical maximum-matching-
based result \cite{Liu2011} when the structural controllability index bound is removed. In deriving this result, we also extend the maximum geometric multiplicity based minimum input characterization
for numerical systems \cite{Zhou2017} to incorporate a controllability index bound.
\item We specialize the polynomial-matrix feedback
construction of \cite{Kucera1981} to obtain a rational
realization attaining the optimal channel count using
polynomially many exact field operations.
Separately, we prove that a channel-optimal input
pattern with at most $n$ input-state connections exists.
\item For dedicated inputs, we show that the problem is solvable in polynomial time when the index bound is $1$ or $2$, and establish NP-hardness for every fixed $k\ge3$
and for $k=\floor{\alpha n}$ with any fixed rational
$\alpha\in(0,1)$. The hardness results hold even when every state has a
self-loop, and deleting self-loops leaves an acyclic
graph. For proportional bounds, hardness
holds even when every directed path in this graph has
at most two edges.
\end{enumerate}
% Although the above computational complexity results for a fixed index bound $k$ concide with \cite{Dey2021}, their results heavily rely on the aforementioned cactus-based characterization for structural controllability index, which turns out to be not necessary. 
%  To circumvent the challenge stemming from the lack of an exact graph-theoretic characterization of the structural controllability index,  we develop an algebraic approach that combines controllability index assignment, matching-based realization techniques, and direct rank analysis of truncated controllability matrices.

For fixed index bounds, our complexity classification agrees with that reported in \cite{Dey2021}. However, the proof in that work relies on the cactus-based necessity subsequently disproved in \cite{Zhang2026}. Our analysis establishes the classification independently of that claim. To address the absence of an exact graph-theoretic characterization of the structural controllability index, we develop an algebraic approach combining controllability index assignment, matching-based realization techniques, and direct rank analysis of truncated controllability matrices.
Section~\ref{sec:problem} presents the preliminaries and problem formulations. Section~\ref{sec:free} establishes the non-dedicated optimum, and Section~\ref{sec:construction} gives an explicit construction. Section~\ref{sec:dedicated} studies dedicated input selection. Section~\ref{sec:conclusion} concludes the paper.

\section{Preliminaries and Problem Formulation}\label{sec:problem}

\subsection{Notation}
Let \(\R,\Q,\C\) denote the real, rational, and complex numbers, respectively.
For a nonnegative integer $a$, write
$[a]=\{1,\ldots,a\}$, with $[0]=\varnothing$.
The cardinality of a finite set \(S\) is denoted by \(|S|\).
The symbols \(\ceil{x}\) and \(\floor{x}\) denote the ceiling and floor of \(x\).
Let \(I\) be the identity matrix and \(\ee_i\) the \(i\)th standard basis vector, with dimensions determined by context.
The notation \(e_i\) is also used for \(\ee_i\) in auxiliary coordinates.
For a state labeled \(v\), write \(\ee_v\) for its coordinate vector.
For a matrix \(M\), \(M^\top\), \(\rank M\), \(\im M\), and \(\ker M\) denote its transpose, rank, column space, and nullspace.
We write \(\spanop\{v_1,\ldots,v_s\}\) for the linear span and \(\dim V\) for the dimension of a subspace \(V\).
The notation \(\diag(M_1,\ldots,M_s)\) denotes a diagonal or block diagonal matrix.

\subsection{Graph theory}
A directed graph is a pair $G=(V,E)$, where $V$
is a finite vertex set and $E\subseteq V\times V$.
Consider a vertex sequence $(v_0,\ldots,v_\ell)$,
$\ell\ge0$, with $(v_{i-1},v_i)\in E$ for
$i=1,\ldots,\ell$.
It is a directed path if all vertices are distinct,
and a directed cycle if $\ell\ge1$, $v_\ell=v_0$,
and $v_0,\ldots,v_{\ell-1}$ are distinct.
Its length is $\ell$, the number of edges.
A self-loop $(v,v)$ is a cycle of length one.
A directed graph is acyclic if it contains no
directed cycle.

A subgraph is spanning if it contains every vertex
of the original graph. Subgraphs are vertex-disjoint
if their vertex sets are pairwise disjoint.
A bipartite graph is an undirected graph whose
vertex set is partitioned into two sets, with every
edge joining a vertex in one set to a vertex in
the other.
In an undirected graph $H$, a matching is a set
of edges with no common endpoints.
We denote the maximum cardinality of a matching
in $H$ by $\nu(H)$.

\subsection{Structured systems and finite-step controllability}
A pattern matrix \(\bar M\in\{0,*\}^{p\times q}\) has fixed zeros and free entries that take real values independently.
Let \(\Patt(\bar M)\) be the set of numerical matrices obtained by assigning real values, including zero, to these free entries.
Define
\(
 \supp(\bar M)=\{(i,j):\bar M_{ij}=*\}.
\)
The generic rank is
\begin{equation}\label{eq:grank}
 \grank(\bar M)=\max_{M\in\Patt(\bar M)}\rank M,
\end{equation}
and equals the numerical rank for almost every choice of the parameters.

The associated bipartite graph \(\mathcal B(\bar M)\) has a column vertex \(c_j\) for each column and a row vertex \(r_i\) for each row, with edge \(\{c_j,r_i\}\) whenever \(\bar M_{ij}=*\).
The generic rank equals its maximum matching size
\cite[Props.~2.1.12 and~2.2.25]{Murota2010}.
For a state pattern \(\Abar\in\{0,*\}^{n\times n}\), the state digraph has vertices \(x_1,\ldots,x_n\) and edge \(x_j\to x_i\) whenever \(\Abar_{ij}=*\).
Thus,
\begin{equation}\label{eq:matchingrank}
 r_A:=\grank(\Abar)=\nu(\mathcal B(\Abar)).
\end{equation}

Consider
\(
 x(\tau+1)=Ax(\tau)+Bu(\tau),
 ~ A\in\R^{n\times n},\ B\in\R^{n\times m}.\)
Here \(x(\tau)\in\R^n\) and \(u(\tau)\in\R^m\) are the state and input, respectively, and \(\tau=0,1,\ldots\).
For \(t\ge1\), define the truncated controllability matrix
\begin{equation}\label{eq:K}
 \mathcal C_t(A,B)=[B,AB,\ldots,A^{t-1}B].
\end{equation}
The \(t\)-step reachable subspace is
\(
 \mathcal R_t(A,B):=\im\mathcal C_t(A,B).
\)
The pair \((A,B)\) is controllable if
\(\rank\mathcal C_n(A,B)=n\).
If \((A,B)\) is controllable, its controllability index is
\begin{equation}\label{eq:index}
 \mu(A,B)=\min\{t\ge1:\rank\mathcal C_t(A,B)=n\}.
\end{equation}
All free entries of $\Abar$ and $\Bbar$ are
mutually independent. For a structured pair \((\Abar,\Bbar)\), we use the convention
\begin{equation}\label{eq:sindex}
 \mu(\Abar,\Bbar)
 =\min\{t\ge1:\grank\mathcal C_t(\Abar,\Bbar)=n\}.
\end{equation}
If no realization of \((\Abar,\Bbar)\) is controllable,
we set \(\mu(\Abar,\Bbar)=+\infty\).
Here, \(\grank\mathcal C_t(\Abar,\Bbar)\) is the maximum rank
of \(\mathcal C_t(A,B)\) over realizations of \((\Abar,\Bbar)\),
using the same parameter for every occurrence of each free entry. Each \(*\) in position \((i,j)\) of \(\Bbar\) represents
a direct connection from input \(j\) to state \(i\).
Throughout the paper, \(k\in[n]\) denotes the prescribed
upper bound on the structural controllability index.

\subsection{Input-design problems}
The first problem allows the input pattern to be designed freely.

\begin{problem}[Minimum number of non-dedicated input channels]\label{prob:free}
Given \(\Abar\in\{0,*\}^{n\times n}\) and \(k\), determine
\begin{equation}\label{eq:freeproblem}
 m_{\rm nd}(\Abar,k)
 =\min\left\{m:\begin{array}{l}
 \exists\Bbar\in\{0,*\}^{n\times m},\\[-1mm]
 \grank\mathcal C_k(\Abar,\Bbar)=n
 \end{array}\right\}.
\end{equation}
All positions of \(\Bbar\) may be selected, and each selected position is an independent parameter.
\end{problem}

The second problem restricts every input to one state. For \(J\subseteq[n]\), define
\(
 E_J=[\ee_j:j\in J].
\)
% Multiplying a column by an independent nonzero scalar does not change any relevant rank, so a dedicated input can be normalized to a standard basis column.
For dedicated inputs acting on \(J\subseteq[n]\), write
\(B=E_JD\), where \(D\) is a nonsingular diagonal matrix.
Since
\(
 \mathcal C_t(A,E_JD)
 =\mathcal C_t(A,E_J)\operatorname{diag}(D,\ldots,D),
\)
the input coefficients do not affect the controllability
index. We therefore use \(E_J\) as the dedicated input matrix.

\begin{problem}[Minimum dedicated input selection]\label{prob:dedopt}
Given \(\Abar\) and \(k\), determine
\begin{equation}\label{eq:dedopt}
 m_{\rm d}(\Abar,k)=
 \min\{|J|:J\subseteq[n],\ \grank\mathcal C_k(\Abar,E_J)=n\}.
\end{equation}
Every state is an admissible actuator location.
\end{problem}

\begin{problem}[Decision version of dedicated input selection]
\label{prob:deddec}
Given a pattern matrix \(\Abar\in\{0,*\}^{n\times n}\),
an index bound \(k\in[n]\), and an integer budget \(b\ge0\),
decide whether
\(
 m_{\rm d}(\Abar,k)\le b.
\)
Equivalently, determine whether there exists a set \(J\subseteq[n]\)
such that
\( |J|\le b,
 ~
 \grank\mathcal C_k(\Abar,E_J)=n.
\)
We study this decision problem for each fixed \(k\ge3\)
and for \(k=\floor{\alpha n}\), where \(\alpha\in\Q\cap(0,1)\)
is fixed and \(n\) is large enough that \(\floor{\alpha n}\ge1\).
\end{problem}

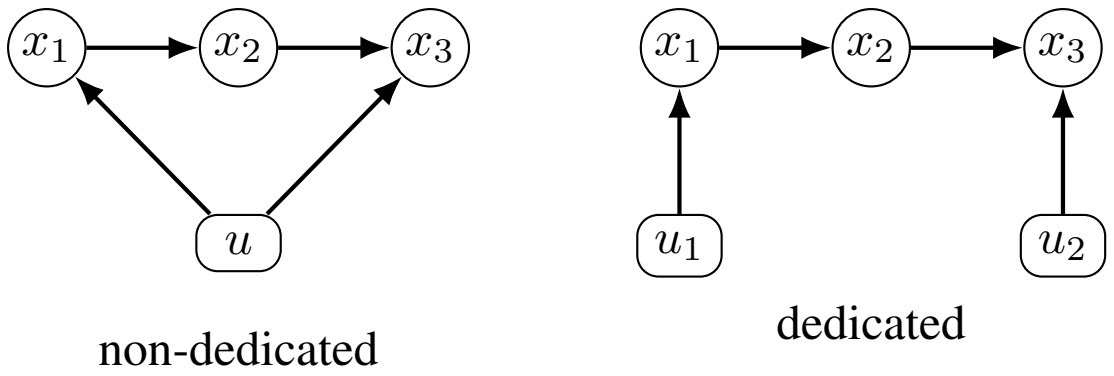
\begin{figure}[t]
\centering
\begin{tikzpicture}[
 state/.style={circle,draw,minimum size=5.5mm,inner sep=0pt},
 input/.style={rectangle,draw,rounded corners,minimum width=6mm,minimum height=4mm},
 arr/.style={-{Latex[length=2mm]},thick},
 node distance=8mm and 8mm,
 scale=.93,transform shape]
\node[state] (x1) {$x_1$};
\node[state,right=of x1] (x2) {$x_2$};
\node[state,right=of x2] (x3) {$x_3$};
\draw[arr] (x1)--(x2);
\draw[arr] (x2)--(x3);
\node[input,below=9mm of x2] (u) {$u$};
\draw[arr] (u)--(x1);
\draw[arr] (u)--(x3);
\node[below=3mm of u] {non-dedicated};

\begin{scope}[xshift=4.5cm]
\node[state] (y1) {$x_1$};
\node[state,right=of y1] (y2) {$x_2$};
\node[state,right=of y2] (y3) {$x_3$};
\draw[arr] (y1)--(y2);
\draw[arr] (y2)--(y3);
\node[input,below=9mm of y1] (u1) {$u_1$};
\node[input,below=9mm of y3] (u2) {$u_2$};
\draw[arr] (u1)--(y1);
\draw[arr] (u2)--(y3);
\node[below=3mm of $(u1)!0.5!(u2)$] {dedicated};
\end{scope}
\end{tikzpicture}
\caption{Two input models. A non-dedicated channel may act on several states, whereas each dedicated channel acts on one state. Both Problems~\ref{prob:free} and \ref{prob:dedopt} minimize channels, not input-state edges.}
\label{fig:models}
\end{figure}

Figure~\ref{fig:models} illustrates the difference between the two input models.

\section{Minimum Number of Non-Dedicated Input Channels}\label{sec:free}

This section determines the minimum number of non-dedicated
input channels required to achieve a structural controllability
index no greater than \(k\). We show that
\(
 m_{\rm nd}(\Abar,k)
 =\max\left\{n-\grank(\Abar),\ceil{\frac nk}\right\},
\)
and that an optimal input pattern can be chosen with at most
\(n\) nonzero entries. The analysis builds on
controllability index assignment for a numerical system and  realization
of \(\Abar\) constructed from a maximum matching. A by-product is a closed-form solution for the minimum number of inputs required to achieve controllability with a controllability index upper bound for numerical systems. 

\subsection{A fixed numerical state matrix}
\label{subsec:fixedA}

We first recall the Smith normal form of a polynomial
matrix. Let \(z\) be an indeterminate.
For \(\mathbb E=\R\) or \(\Q\), let \(\mathbb E[z]\)
denote the ring of polynomials in \(z\) with coefficients
in \(\mathbb E\). For a polynomial \(f\), \(\deg f\) denotes its degree.
For \(f,g\in\mathbb E[z]\), \(f\mid g\) means that
\(g=fh\) for some \(h\in\mathbb E[z]\).
Two polynomials are coprime if they have no common nonconstant factor.
A square polynomial matrix
\(P(z)\in\mathbb E[z]^{r\times r}\) is called
nonsingular if \(\det P(z)\not\equiv0\).

A polynomial matrix \(U(z)\) is called unimodular
if its determinant is a nonzero constant.
Two nonsingular polynomial matrices
\(P(z),\widetilde P(z)\) are unimodularly equivalent
if there exist unimodular matrices \(U(z)\) and
\(V(z)\) such that
\(
\widetilde P(z)=U(z)P(z)V(z).
\)
We denote unimodular equivalence by
\(P\sim_{\mathrm u}\widetilde P\).

By the Smith normal form theorem, every nonsingular
polynomial matrix admits a diagonal form
\(
U(z)P(z)V(z)
=\diag(s_1(z),\ldots,s_r(z)),
\)
where \(s_i(z)\) are monic polynomials, meaning that
their leading coefficients are one, and satisfy
\(
s_1(z)\mid s_2(z)\mid\cdots\mid s_r(z).
\)
The polynomials \(s_1(z),\ldots,s_r(z)\) are called
the Smith invariant factors of \(P(z)\).
Factors equal to one are called unit factors and
are omitted when considering nonconstant invariant
factors. Moreover, unimodularly equivalent polynomial
matrices have the same monic invariant factors
\cite[Sec.~7.1, Thm.~7.2 and Cor.~7.3]{Trentelman2001}.

In particular, consider \(P(z)=zI-A\), where
\(A\in\mathbb E^{n\times n}\). Since
\(\det(zI-A)\) is a monic polynomial of degree \(n\),
\(zI-A\) is nonsingular as a polynomial matrix.
Denote its nonconstant monic invariant factors,
ordered in reverse divisibility order, by
\(c_1(z),\ldots,c_q(z)\), so that
\(
c_{i+1}(z)\mid c_i(z).
\)
Since the product of the Smith invariant factors
equals \(\det(zI-A)\), we have
\(
\prod_{i=1}^{q}c_i(z)=\det(zI-A).
\)

Let
\(
d_i=\deg c_i,
~
d_1\ge\cdots\ge d_q>0,
~
\sum_{i=1}^{q}d_i=n.
\)
We write \(q(A)=q\) for the number of nonconstant
Smith invariant factors of \(zI-A\).

A classical property of these invariant factors is
that their number equals the maximum geometric
multiplicity of the eigenvalues of \(A\). Thus,
over \(\mathbb C\),
\begin{equation}\label{eq:qA}
q(A)=
\max_{\lambda\in\sigma(A)}
\dim\ker(\lambda I-A).
\end{equation}
Here \(\sigma(A)\) denotes the set of eigenvalues of \(A\).
Indeed, the geometric multiplicity of an eigenvalue
\(\lambda\) equals the number of invariant factors
divisible by \(z-\lambda\). Since the smallest
nonconstant invariant factor divides all the others,
a complex root of this factor is shared by all
\(q\) nonconstant invariant factors.

For two nonincreasing vectors of equal length and equal sum, \(a\succeq b\) denotes majorization: \(\sum_{i=1}^j a_i\ge\sum_{i=1}^j b_i\) for every \(j\).

% For a controllable pair \((A,B)\) with \(m\) inputs,
% the controllability indices are the unique integers
% \(\beta_1\ge\cdots\ge\beta_m\ge0\) satisfying
% \begin{equation}\label{eq:indexrank}
%  \rank\mathcal C_t(A,B)
%  =\sum_{j=1}^m\min\{t,\beta_j\},
%  \qquad t\ge1.
% \end{equation}
% In particular, they satisfy
% \(
%  \sum_{j=1}^m\beta_j=n,
% ~
%  \mu(A,B)=\beta_1.
% \)
For a controllable pair \((A,B)\) with \(m\) inputs, set
\[
 r_0=0,\quad
 r_t=\rank\mathcal C_t(A,B),\quad
 \delta_t=r_t-r_{t-1},\quad t\in[n].
\]
The increment \(\delta_t\) counts the new independent
directions obtained at step \(t\).
The controllability indices are defined by
\(
 \beta_j=|\{t\in[n]:\delta_t\ge j\}|,~j\in[m].
\)
They satisfy
\(\beta_1\ge\cdots\ge\beta_m\ge0\),
\(\sum_{j=1}^m\beta_j=n\), and
\(\mu(A,B)=\beta_1\).
Moreover,
\begin{equation}\label{eq:indexrank}
 \rank\mathcal C_t(A,B)
 =\sum_{j=1}^m\min\{t,\beta_j\},\qquad t\ge1.
\end{equation}

\begin{lemma}[Classical controllability index assignment
\cite{Zaballa1988,zaballa2001feedback}]
\label{lem:assignment}
Let \(A\in\R^{n\times n}\), and let \(q=q(A)\).
For \(q\le m\le n\), pad \((d_1,\ldots,d_q)\)
with zeros to length \(m\), obtaining \(\widetilde d\).
Let \(\beta_1\ge\cdots\ge\beta_m>0\) be integers
satisfying \(\sum_{j=1}^m\beta_j=n\).
There exists \(B\in\R^{n\times m}\) such that
\((A,B)\) is controllable with controllability indices
\(\beta_1,\ldots,\beta_m\) if and only if
\(
 \widetilde d\succeq\beta.
\)
\end{lemma}

% This assignment result is consistent with the
% Brunovsk\'y classification of controllable pairs
% \cite{Brunovsky1970}.

\begin{lemma}[Balanced index vector]\label{lem:balanced}
Let \(1\le m\le n\), write \(n=am+s\) with \(0\le s<m\), and define
\begin{equation}\label{eq:beta}
 \beta^{\rm bal}=
 (\underbrace{a+1,\ldots,a+1}_{s},
  \underbrace{a,\ldots,a}_{m-s}).
\end{equation}
Every nonincreasing nonnegative integer vector of length \(m\) and sum \(n\) majorizes \(\beta^{\rm bal}\), and
\(
 \beta^{\rm bal}_1=\ceil{n/m}.
\)
\end{lemma}

\begin{proof}
If two entries of a nonincreasing integer vector differ by at least two, transfer one unit from a largest entry to a smallest entry and reorder. This elementary balancing operation cannot increase any partial sum of the largest \(j\) entries. Repeating it terminates because the sum of squared entries strictly decreases. At termination the entries differ by at most one, and the total sum uniquely determines the vector in \eqref{eq:beta}. The expression for the largest entry follows from Euclidean division of \(n\) by \(m\).
\end{proof}

We write \(\operatorname{col}(B)\) for the number
of columns of \(B\).
\begin{proposition}[Fixed numerical state matrix]\label{prop:numerical}
For any \(A\in\R^{n\times n}\) and any \(1\le k\le n\),
\begin{equation}\label{eq:numopt}
 \min_B\{\operatorname{col}(B):\rank\mathcal C_k(A,B)=n\}
 =\max\{q(A),\ceil{n/k}\}.
\end{equation}
\end{proposition}

\begin{proof}
We prove the lower and upper bounds separately.

\smallskip
\noindent\textbf{Necessity.}
Suppose that \(B\in\R^{n\times m}\) satisfies
\(\rank\mathcal C_k(A,B)=n\). We show that
\(
 m\ge \max\{q(A),\ceil{n/k}\}.
\)

First, since \(\mathcal C_k(A,B)\) has \(km\) columns, its full
row rank requires
\begin{equation}\label{eq:lbcols}
 km\ge n,
 \qquad\text{hence}\qquad
 m\ge\ceil{n/k}.
\end{equation}

Second, full row rank of \(\mathcal C_k(A,B)\) implies that
\((A,B)\) is controllable. By the Popov--Belevitch--Hautus (PBH) criterion,
\(
 \rank[\lambda I-A\ \ B]=n,
 ~ \forall\,\lambda\in\C.
\)
On the other hand,
\[
\begin{aligned}
 n
 &=\rank[\lambda I-A\ \ B]\\
 &\le \rank(\lambda I-A)+\rank B\\
 &\le n-\dim\ker(\lambda I-A)+m.
\end{aligned}
\]
Consequently,
\(
 m\ge\dim\ker(\lambda I-A),
 ~\forall\,\lambda\in\C.
\)
Taking the maximum over \(\lambda\in\C\) gives
\begin{equation}\label{eq:lbq}
 m\ge q(A).
\end{equation}
Combining \eqref{eq:lbcols} and \eqref{eq:lbq}, we obtain
\(
 m\ge\max\{q(A),\ceil{n/k}\}.
\)
Thus the right-hand side of \eqref{eq:numopt} is a lower
bound on the minimum number of input columns.

\smallskip
\noindent\textbf{Sufficiency.}
We now construct a matrix \(B\) attaining this lower bound.
Set
\(
 m_0=\max\{q(A),\ceil{n/k}\}.
\)
Since \(q(A)\le n\) and \(\ceil{n/k}\le n\), we have
\(
 q(A)\le m_0\le n.
\)

Let \(\widetilde d\) be the invariant-factor degree vector
of \(A\), padded with zeros to length \(m_0\).
Let \(\beta^{\rm bal}\) be the balanced vector in
Lemma~\ref{lem:balanced}, with \(m=m_0\).
% Consider the balanced integer vector
% \[
%  \beta^{\mathrm{bal}}
%  =(\ceil{n/m_0},\ldots)
% \]
% more precisely, writing
% \(
%  n=a m_0+r,~0\le r<m_0,
% \)
% define
% \[
%  \beta^{\mathrm{bal}}
%  =(a+1,\ldots,a+1,a,\ldots,a).
% \]
% This vector is nonincreasing, has \(m_0\) positive
% entries, and satisfies
% \[
%  \sum_{j=1}^{m_0}\beta_j^{\mathrm{bal}}=n,
%  \qquad
%  \beta_1^{\mathrm{bal}}=\ceil{n/m_0}.
% \]

By Lemma~\ref{lem:balanced}, the padded invariant-factor
degree vector majorizes \(\beta^{\mathrm{bal}}\):
\(
 \widetilde d\succeq\beta^{\mathrm{bal}}.
\)
Since \(q(A)\le m_0\le n\), the hypotheses of
Lemma~\ref{lem:assignment} are satisfied. Hence there
exists \(B\in\R^{n\times m_0}\) such that \((A,B)\)
is controllable and has controllability indices
\(\beta^{\mathrm{bal}}\).

It remains to verify that this \(B\) achieves full row
rank within \(k\) steps. By the definition of \(m_0\),
\(
 m_0\ge\ceil{n/k}\ge n/k,
\)
and therefore
\(
 \beta_1^{\mathrm{bal}}
 =\ceil{n/m_0}\le k.
\)
Thus every controllability index satisfies
\(\beta_j^{\mathrm{bal}}\le k\). Applying
\eqref{eq:indexrank}, we obtain
\begin{equation*}
 \rank\mathcal C_k(A,B)
 =\sum_{j=1}^{m_0}\min\{k,\beta_j^{\mathrm{bal}}\}
=\sum_{j=1}^{m_0}\beta_j^{\mathrm{bal}}=n.
\end{equation*}
Therefore, a feasible matrix \(B\) with exactly \(m_0\)
columns exists, which yields
\(
 \min_B\{\operatorname{col}(B):
       \rank\mathcal C_k(A,B)=n\}
 \le m_0.
\)

Combining this upper bound with the lower bound established
in the necessity part proves \eqref{eq:numopt}.
\end{proof}

\begin{remark}[Relation to minimum inputs for a fixed state matrix]
For a prescribed numerical \(A\), Zhou \cite{Zhou2017} proved that the minimum number of freely designed real input channels needed for eventual controllability is its maximum geometric multiplicity \(q(A)\). Proposition~\ref{prop:numerical} recovers this value at \(k=n\) and adds the finite-step requirement through the necessary column-count term \(\ceil{n/k}\). Its sufficiency follows from classical controllability index assignment \cite{Zaballa1988,zaballa2001feedback}. The structural problem below is to select a realization \(A_0\in\Patt(\Abar)\) whose value of \(q(A_0)\) is as small as possible while respecting the state pattern.
\end{remark}

\subsection{A state realization obtained from a maximum matching}

\begin{lemma}[Matching realization]\label{lem:witness}
For every independent-parameter state pattern \(\Abar\), there exists a rational realization \(A_0\in\Patt(\Abar)\cap\Q^{n\times n}\) such that
\begin{equation}\label{eq:witness}
 \rank A_0=r_A,
 \qquad
 q(A_0)=\max\{1,n-r_A\}.
\end{equation}
Such a realization can be constructed from any maximum matching of the state bipartite graph.
\end{lemma}

\begin{proof}
Choose a maximum matching of size \(r_A\) in
\(\mathcal B(\Abar)\).
Retain all \(n\) state vertices and only the directed
state edges corresponding to this matching.
Each vertex then has at most one incoming and one
outgoing retained edge.
Thus, the resulting spanning subgraph consists of
vertex-disjoint directed paths and cycles.
A vertex with no incident retained edge is counted
as a path consisting of one vertex and no edges.
A retained self-loop forms a cycle with one vertex.

Let \(p\) be the number of path components, including
those consisting of a single vertex.
Each path has one fewer edge than vertices, whereas
each cycle has the same number of edges as vertices.
Since the subgraph has \(n\) vertices and \(r_A\) edges,
\(
 p=n-r_A.\)

Assign weight one to every selected path edge. On the
\(j\)th cycle, assign a distinct prime \(\rho_j\) to one
edge and weight one to all other edges. Set all unselected
allowed entries to zero. The resulting matrix \(A_0\)
has exactly \(r_A\) nonzero entries in distinct rows and
columns, and hence
\(
 \rank A_0=r_A.
\)

It remains to determine \(q(A_0)\). After a simultaneous
permutation of rows and columns, \(A_0\) is block diagonal
with one block for each path or cycle. Each path block is
nilpotent with nullity one at \(\lambda=0\), whereas every
cycle block is nonsingular. Thus
\(
 \dim\ker A_0=p.
\)

For a cycle of length \(a_j\), ordering its vertices
along the cycle gives the corresponding block
\[
C_j=
\begin{bmatrix}
0&0&\cdots&0&\rho_j\\
1&0&\cdots&0&0\\
0&1&\ddots&0&0\\
\vdots&\ddots&\ddots&\vdots&\vdots\\
0&\cdots&0&1&0
\end{bmatrix}.
\]
For \(a_j=1\), the cycle block is \(C_j=[\rho_j]\). Its characteristic polynomial is therefore
\(
f_j(z)=\det(zI-C_j)=z^{a_j}-\rho_j.
\)
Each cycle block has one-dimensional eigenspaces.
Moreover, the polynomials \(f_i\) and \(f_j\) are
coprime for \(i\ne j\): a common root would imply
\(\rho_i^{a_j}=\rho_j^{a_i}\), contradicting the
unique prime factorization. Thus distinct cycle blocks
have disjoint spectra.

Since the path blocks are nilpotent with nullity one,
whereas the cycle blocks are nonsingular, we obtain
\[
\dim\ker A_0=p,\quad
\dim\ker(\lambda I-A_0)\le1
\quad\text{for all }\lambda\ne0.
\]
Consequently,
\(
q(A_0)=\max\{1,p\}
      =\max\{1,n-r_A\}.
\)
This proves \eqref{eq:witness}.
\end{proof}

\begin{remark}
The zero values assigned to unselected allowed entries in Lemma~\ref{lem:witness} are used only to construct a numerical witness. They do not mean that the final structural model removes those allowed entries. The passage back to the original pattern is justified by the nonzero-minor argument below.
\end{remark}
A minor is the determinant of a square submatrix.
A full-order minor of a matrix with \(n\) rows is an \(n\times n\) minor.
\begin{lemma}[From numerical to structural feasibility]\label{lem:lifting}
Let \(A_0\in\Patt(\Abar)\) and \(B_0\in\Patt(\Bbar)\). If
\(
 \rank\mathcal C_k(A_0,B_0)=n,
\)
then
\(
 \grank\mathcal C_k(\Abar,\Bbar)=n.
\)
\end{lemma}

\begin{proof}
Choose \(n\) columns of \(\mathcal C_k(A_0,B_0)\) whose determinant is nonzero. The determinant of the same submatrix of \(\mathcal C_k(\Abar,\Bbar)\) is a polynomial in the independent structural parameters. Since it takes a nonzero value at \((A_0,B_0)\), it is not the zero polynomial. Hence the corresponding minor is nonzero for almost every realization, and the generic row rank is \(n\).
\end{proof}

\subsection{Exact optimum for the structural problem}

\begin{theorem}[Minimum number of non-dedicated input channels]\label{thm:free}
For every independent-parameter pattern \(\Abar\in\{0,*\}^{n\times n}\) and every \(1\le k\le n\),
\begin{equation}\label{eq:main}
 m_{\rm nd}(\Abar,k)
 =\max\left\{n-\grank(\Abar),\ceil{\frac nk}\right\}.
\end{equation}
Moreover, there exists an optimal input pattern \(\Bbar\) satisfying
\begin{equation}\label{eq:sparseexistence}
 |\supp(\Bbar)|\le n.
\end{equation}
\end{theorem}
\begin{proof}
We first establish the lower bound. Let a feasible
input pattern use \(m\) input channels. By feasibility,
there exists a numerical realization \((A,B)\) such that
\(\rank\mathcal C_k(A,B)=n\). Since \(\mathcal C_k(A,B)\) has \(km\)
columns, we obtain
\(
 km\ge n,
 ~\text{hence}~
 m\ge\ceil{n/k}.
\)
Moreover, the PBH criterion at \(\lambda=0\) gives
\(\rank[-A\ \ B]=n\). Consequently,
\(
 n\le\rank A+\rank B\le r_A+m,
\)
which yields
\(
 m\ge n-r_A.
\)
Combining the two bounds, we obtain
\(
 m\ge\max\{n-r_A,\ceil{n/k}\}.
\)

We next prove the matching upper bound. Set
\(
 m^\star=\max\{n-r_A,\ceil{n/k}\}.
\)
By Lemma~\ref{lem:witness}, there exists a numerical
realization \(A_0\) of \(\Abar\) such that
\(
 q(A_0)=\max\{1,n-r_A\}\le m^\star.
\)
Since \(k\le n\), we have \(\ceil{n/k}\ge1\).
Thus Proposition~\ref{prop:numerical} gives a numerical
input matrix \(B_0\) with exactly
\[
 \max\{q(A_0),\ceil{n/k}\}
 =\max\{n-r_A,\ceil{n/k}\}
 =m^\star
\]
columns and satisfying
\(\rank\mathcal C_k(A_0,B_0)=n\).
Let \(\Bbar_0\) be the input pattern obtained by
placing a star at each nonzero entry of \(B_0\).
By Lemma~\ref{lem:lifting}, \(\Bbar_0\) is structurally
feasible. Hence the lower bound is attainable, proving
\eqref{eq:main}.

It remains to prove \eqref{eq:sparseexistence}.
Since \(\Bbar_0\) is structurally feasible, there exists
an \(n\times n\) minor polynomial \(P\) of
\(\mathcal C_k(\Abar,\Bbar_0)\) that is not identically zero.
Let \(\theta\) denote the free parameters of \(\Abar\).
Let \(b=(b_{ij})\) collect the independent input
parameters, indexed by
\((i,j)\in\operatorname{supp}(\Bbar_0)\).

Each column of \(\mathcal C_k(\Abar,\Bbar_0)\) is linear and
homogeneous in the input parameters. By the
multilinearity of the determinant, \(P\) is therefore
homogeneous of total degree \(n\) in these parameters.
After collecting like terms, write
\[
 P(\theta,b)
 =\sum_{|\alpha|=n}p_\alpha(\theta)b^\alpha,
 \qquad
 b^\alpha
 =\prod_{(i,j)\in\operatorname{supp}(\Bbar_0)}
 b_{ij}^{\alpha_{ij}},
\]
where \(\alpha_{ij}\) are nonnegative integers and
\(|\alpha|=\sum_{(i,j)}\alpha_{ij}\).
Since \(P\) is not identically zero, there exists an
exponent vector \(\alpha^\star\) such that
\(p_{\alpha^\star}(\theta)\) is not identically zero.

Let
\(
 S=\{(i,j):\alpha^\star_{ij}>0\}.
\)
Since every position in \(S\) contributes at least one
to the total degree, we have
\(
 |S|\le\sum_{(i,j)}\alpha^\star_{ij}=n.
\)

Now retain only the input positions in \(S\), setting
all other allowed input entries to zero, and denote the
resulting pattern by \(\Bbar_1\). Equivalently, this
amounts to setting \(b_{ij}=0\) for all
\((i,j)\notin S\) in the minor polynomial \(P\).
The monomial \(b^{\alpha^\star}\) survives this
substitution with its original nonzero coefficient
\(p_{\alpha^\star}(\theta)\). Since like terms have
already been collected, no distinct monomial can
contribute to this same monomial after the substitution.
Hence the restricted minor remains a nonzero polynomial,
which implies
\(
 \grank\mathcal C_k(\Abar,\Bbar_1)=n,
 ~
 |\operatorname{supp}(\Bbar_1)|=|S|\le n.
\)

Finally, suppose that some column of \(\Bbar_1\) is
identically zero. Then the corresponding column of
every numerical realization \(B_1\) is zero, and so
are all its iterates under \(A\). Consequently, deleting
this input column does not change the rank of
\(\mathcal C_k(A,B_1)\), and hence preserves structural
feasibility. This would yield a feasible pattern with
fewer than \(m^\star\) input channels, contradicting
the lower bound established above. Therefore, every
column of \(\Bbar_1\) is nonzero, and \(\Bbar_1\)
remains channel-optimal while satisfying
\eqref{eq:sparseexistence}.
\end{proof}

\begin{remark}[Relation to the maximum-matching minimum-input formula]
The maximum-matching benchmark associated with Liu, Slotine, and Barab\'asi \cite{Liu2011} is \(\max\{1,n-r_A\}\). Theorem~\ref{thm:free} recovers this eventual-controllability value when \(k=n\) and extends the minimum-channel formula to a prescribed finite-step index bound through \(\ceil{n/k}\). This comparison concerns the number of freely designed input channels. If each input must instead actuate exactly one state, maximum matching alone need not determine the optimum: every state must also be reachable from an actuated
state \cite{pequito2015framework}. The dedicated model is treated separately in Section~\ref{sec:dedicated}.
\end{remark}

\begin{remark}[Channel optimality and input sparsity]
Theorem~\ref{thm:free} optimizes the number of columns of \(\Bbar\). Equation~\eqref{eq:sparseexistence} is an additional existence statement about the number of nonzero positions. The proof of \eqref{eq:sparseexistence} selects a surviving determinant monomial and does not by itself give a polynomial-time procedure for finding the corresponding sparse pattern.
\end{remark}

% \begin{remark}[Why a path count alone is insufficient]
% The proof of Theorem~\ref{thm:free} does not infer generic full rank from vertex-disjoint paths in a time-expanded graph. Repeated copies of the same state or input edge carry the same structural parameter, so different path families can contribute the same determinant monomial with opposite signs. This is precisely the type of algebraic dependence that makes an exact graph-only characterization of the structural index delicate \cite{Zhang2026}. The proof above instead exhibits a numerical full-rank minor of the controllability matrix and then invokes Lemma~\ref{lem:lifting}.
% \end{remark}

\section{Constructing an Optimal Non-Dedicated Input Pattern}\label{sec:construction}

This section constructs a rational pair \((A_0,B_0)\) attaining the optimal channel count and satisfying \(\rank\mathcal C_k(A_0,B_0)=n\).
The construction specializes the polynomial-matrix feedback method of Ku\v{c}era \cite{Kucera1981} to balanced controllability indices.

\subsection{Balancing the polynomial column degrees}
The construction uses the polynomial-matrix notions introduced in Section~\ref{subsec:fixedA}.

For a nonsingular polynomial matrix
\(C(z)\in\Q[z]^{m\times m}\), let \(p_j(z)\)
denote its \(j\)th column.
Its degree \(r_j\) is the largest degree of its
nonzero entries. Write
\(
 p_j(z)=h_jz^{r_j}+\text{lower-degree terms}.
\)
The leading-column coefficient matrix is
\(
 C_H=[h_1,\ldots,h_m].
\)
We now apply the Smith normal form construction to
the numerical realization \(A_0\) obtained in
Lemma~\ref{lem:witness}. Let
\(c_1(z),\ldots,c_q(z)\) denote the nonconstant
monic invariant factors of \(zI-A_0\), ordered
in reverse divisibility order, where
\(q=q(A_0)\). Since
\(
\prod_{j=1}^q c_j(z)=\det(zI-A_0),
\)
we have
\(
\sum_{j=1}^q\deg c_j(z)=n.
\)

Set \(m=m_{\rm nd}(\Abar,k)\) as given by \eqref{eq:main}, and let
\(\beta=\beta^{\rm bal}\) be the balanced vector
in \eqref{eq:beta} for this value of \(m\). Since
\(q(A_0)\le m\), we introduce the
initial \(m\times m\) polynomial matrix
\begin{equation}\label{eq:Cinit}
C^{(0)}(z)
=
\diag(c_1(z),\ldots,c_q(z),1,\ldots,1).
\end{equation}
The additional unit entries only pad the number
of polynomial columns to \(m\), without changing
the nonconstant Smith invariant factors.

Since every \(c_j(z)\) is monic, the leading
coefficient vector of each column of
\(C^{(0)}(z)\) is the corresponding standard
basis vector. Consequently,
\(
(C^{(0)})_H=I_m,
~
\sum_{j=1}^m r_j^{(0)}=n,
\)
where \(r_j^{(0)}\) denotes the degree of the
\(j\)th column of \(C^{(0)}(z)\).

% For a nonsingular polynomial matrix
% \(C(z)\in\Q[z]^{m\times m}\), write its
% \(j\)th column as
% \[
% p_j(z)
% =
% h_jz^{r_j}+\text{lower-degree terms},
% \]
% where \(r_j\) is the column degree and
% \(h_j\in\Q^m\) is the leading coefficient vector.
% Define the leading-column coefficient matrix
% \[
% C_H=[h_1,\ldots,h_m].
% \]

In the present construction, the initial matrix
\(C^{(0)}(z)\) already satisfies
\((C^{(0)})_H=I_m\). We maintain this
normalization throughout the degree-balancing
process. Whenever a degree transfer produces
a nonsingular leading-column coefficient matrix,
a constant nonsingular row transformation
restores this normalization.

\begin{lemma}[One degree transfer {\cite[Lemma~2]{Kucera1981}}]\label{lem:transfer}
Suppose \(C_H=I_m\) and \(r_i<r_j\). By unimodular polynomial row and column operations, followed by a constant nonsingular row normalization, one can obtain a matrix \(C'(z)\) with the same invariant factors, \((C')_H=I_m\), and column degrees
\begin{equation}\label{eq:transfer}
 r'_i=r_i+1,
 \qquad
 r'_j=r_j-1,
 \qquad
 r'_a=r_a\quad(a\ne i,j).
\end{equation}
\end{lemma}

\begin{proof}
Since \(C_H=I_m\), the \(a\)th column can be written as
\(
c_a(z)=e_a z^{r_a}+\text{lower-degree terms}.
\)

First perform the unimodular row operation
\(
\text{row }j\leftarrow \text{row }j+z\,\text{row }i,
\)
and denote the resulting matrix by \(\widehat C(z)\).

The \(i\)th column now has leading term
\(e_jz^{r_i+1}\), so
\(\deg\widehat c_i=r_i+1\).
For any \(a\ne i,j\), the \(i\)th entry of \(c_a(z)\)
has degree at most \(r_a-1\). Hence the row operation
increases the degree of its \(j\)th entry to at most
\(r_a\), while its \(a\)th entry retains the leading
term \(z^{r_a}\). Thus,
\(
\deg\widehat c_a=r_a,~ a\ne i,j.
\)

Let \(\eta e_j\) be the coefficient vector of
\(z^{r_j}\) in \(\widehat c_j(z)\), where
\(\eta\in\Q\) may be zero. Set
\(d=r_j-r_i-1\ge0\), and perform the unimodular
column operation
\(
\text{col }j\leftarrow
\text{col }j-\eta z^d\,\text{col }i.
\)
Since the leading term of \(\widehat c_i(z)\) is
\(e_jz^{r_i+1}\), this operation cancels the
degree-\(r_j\) term of column \(j\). It modifies no
other column. Consequently, the resulting matrix
\(\widetilde C(z)\) satisfies
\[
\widetilde r_i=r_i+1,\qquad
\widetilde r_j\le r_j-1,\qquad
\widetilde r_a=r_a\quad(a\ne i,j),
\]
where \(\widetilde r_a\) denotes the degree of its
\(a\)th column.

Since \(C_H=I_m\), we have
\(
\deg\det C(z)=\sum_{a=1}^m r_a.
\)
Both operations are unimodular, so
\(\det\widetilde C(z)=\det C(z)\). Using
\(\deg\det\widetilde C(z)\le
\sum_{a=1}^m\widetilde r_a\), we obtain
\(
\sum_{a=1}^m r_a
=\deg\det\widetilde C(z)
\le\sum_{a=1}^m\widetilde r_a
\le\sum_{a=1}^m r_a.
\)
Thus equality holds throughout, yielding
\(\widetilde r_j=r_j-1\). Moreover, equality between
the determinant degree and the sum of the column
degrees implies that the leading-column coefficient
matrix \(\widetilde C_H\) is nonsingular.

Finally, premultiply \(\widetilde C(z)\) by the
constant nonsingular matrix \(\widetilde C_H^{-1}\).
This restores the normalization \(C'_H=I_m\) without
changing any column degree. All transformations are
unimodular, so the Smith invariant factors are
preserved. Hence \(C'(z)\) satisfies
\eqref{eq:transfer}.
\end{proof}

Starting from \(C^{(0)}(z)\), we repeatedly apply
Lemma~\ref{lem:transfer} to a largest-degree
column and a smallest-degree column whenever
their degrees differ by at least two.

Since each transfer preserves the determinant
up to a nonzero constant and maintains
\(C_H=I_m\), the sum of the column degrees
remains equal to \(n\) throughout the process.
% Moreover, the potential
% \(
% \Phi(C)=\sum_{j=1}^m r_j^2
% \)
% strictly decreases at each transfer, by at least
% two. Since its initial value is at most \(n^2\),
% the procedure terminates after at most
% \(\lfloor n^2/2\rfloor\) transfers.

At termination, the largest and smallest column
degrees differ by at most one. Together with
\(\sum_{j=1}^m r_j=n\), this implies that the
resulting column-degree vector is precisely
the balanced vector \(\beta\) defined in
\eqref{eq:beta}. Reordering rows and columns
simultaneously, we obtain the final
matrix \(C^\star(z)\), with \(j\)th column \(C_j^\star(z)\),
such that
\(
\deg C_j^\star(z)=\beta_j,~
(C^\star)_H=I_m.
\)

\subsection{An auxiliary controllable pair and feedback}

Index the standard basis of \(\Q^n\) by
\(e_{j,r}\), \(j\in[m]\), \(1\le r\le\beta_j\).
Here \(e_{j,r}\) is another indexing of the coordinate vectors \(\ee_i\).

Let \(\varepsilon_1,\ldots,\varepsilon_m\) denote
the standard basis vectors of the \(m\)-dimensional
input space. Define the auxiliary pair
\((A_\beta,B_\beta)\) in Brunovský chain form
\cite{Brunovsky1970} by
\begin{equation}\label{eq:brun}
 A_\beta e_{j,r}=
 \begin{cases}
 e_{j,r+1},&r<\beta_j,\\
 0,&r=\beta_j,
 \end{cases}
 \qquad
 B_\beta\varepsilon_j=e_{j,1}.
\end{equation}

By construction, for every \(j\in[m]\) and
\(s\ge0\),
\[
 A_\beta^sB_\beta\varepsilon_j=
 \begin{cases}
 e_{j,s+1},&s<\beta_j,\\
 0,&s\ge\beta_j.
 \end{cases}
\]
Thus, the nonzero columns of
\(\mathcal C_t(A_\beta,B_\beta)\) are precisely the
basis vectors
\(
 \{e_{j,r}:j\in[m],\
 1\le r\le\min\{t,\beta_j\}\}.
\)
Since these vectors are linearly independent,
we obtain
\begin{equation}\label{eq:brunrank}
 \rank\mathcal C_t(A_\beta,B_\beta)
 =\sum_{j=1}^m\min\{t,\beta_j\}.
\end{equation}
In particular, taking
\(t\ge\max_j\beta_j\) gives
\(\rank\mathcal C_t(A_\beta,B_\beta)=n\).
Hence \((A_\beta,B_\beta)\) is controllable,
and \eqref{eq:brunrank} shows that its
controllability indices are precisely
\(\beta_1,\ldots,\beta_m\).

Define
\begin{align}
 D_\beta(z)&=\diag(z^{\beta_1},\ldots,z^{\beta_m}),\label{eq:D}\\
 N_\beta(z)&=[\nu_1(z),\ldots,\nu_m(z)],\nonumber\\
 \nu_j(z)&=\sum_{r=1}^{\beta_j}z^{\beta_j-r}e_{j,r}.
 \label{eq:N}
\end{align}
For each \(j\in[m]\), the definition of \(A_\beta\)
gives
\[
\begin{aligned}
(zI-A_\beta)\nu_j(z)
&=\sum_{r=1}^{\beta_j}
z^{\beta_j-r+1}e_{j,r}
-\sum_{r=1}^{\beta_j-1}
z^{\beta_j-r}e_{j,r+1}\\
&=z^{\beta_j}e_{j,1}\\
&=B_\beta\varepsilon_j z^{\beta_j}.
\end{aligned}
\]
Collecting these identities for all \(j\in[m]\)
yields
\(
(zI-A_\beta)N_\beta(z)
=B_\beta D_\beta(z).
\)

Because \((C^\star)_H=I_m\), the \(j\)th column has a unique expansion
\begin{equation}\label{eq:columnexpansion}
 C_j^\star(z)
 =z^{\beta_j}\varepsilon_j
 +\sum_{r=1}^{\beta_j}\ell_{j,r}z^{\beta_j-r},
 \qquad \ell_{j,r}\in\Q^m.
\end{equation}
Define the constant matrix \(L\in\Q^{m\times n}\) by
\begin{equation}\label{eq:Ldef}
 L e_{j,r}=\ell_{j,r}.
\end{equation}
Then
\begin{equation}\label{eq:key}
 C^\star(z)=D_\beta(z)+LN_\beta(z).
\end{equation}

Under the static state feedback \(u=v-Lx\), the
auxiliary pair has state matrix
\(A_\beta-B_\beta L\) and input matrix \(B_\beta\).
\begin{lemma}[Feedback and invariant factors {\cite[Lemma~1]{Kucera1981}}]
\label{lem:feedback}
The polynomial matrices
\[
zI-(A_\beta-B_\beta L)
\quad\text{and}\quad
D_\beta+LN_\beta
\]
have the same nonconstant Smith invariant factors.
\end{lemma}

\begin{proof}
Let
\(
M(z)=zI-(A_\beta-B_\beta L)
=zI-A_\beta+B_\beta L.
\)
Its \((j,r)\)th column is
\[
c_{j,r}(z)=
\begin{cases}
ze_{j,r}-e_{j,r+1}+B_\beta\ell_{j,r},
&r<\beta_j,\\
ze_{j,\beta_j}+B_\beta\ell_{j,\beta_j},
&r=\beta_j.
\end{cases}
\]

For each chain \(j\), successively perform the
unimodular column operations
\(
c_{j,r}\leftarrow c_{j,r}+zc_{j,r-1},
~ r=2,\ldots,\beta_j,
\)
where the preceding column has already been updated.

By induction, the resulting nonterminal columns
satisfy
\[
c_{j,r}(z)
=-e_{j,r+1}+z^re_{j,1}
+B_\beta\sum_{s=1}^{r}
z^{r-s}\ell_{j,s},
\qquad r<\beta_j.
\]
The terminal column becomes
\[
\begin{aligned}
c_{j,\beta_j}(z)
&=z^{\beta_j}e_{j,1}
+B_\beta\sum_{s=1}^{\beta_j}
z^{\beta_j-s}\ell_{j,s}\\
&=B_\beta\left(
z^{\beta_j}\varepsilon_j+
\sum_{s=1}^{\beta_j}
z^{\beta_j-s}\ell_{j,s}
\right)\\
&=B_\beta(D_\beta+LN_\beta)\varepsilon_j,
\end{aligned}
\]
where we used \(e_{j,1}=B_\beta\varepsilon_j\)
and the definitions of \(D_\beta\) and \(N_\beta\).

Collect the non-head basis vectors
\(e_{j,r+1}\), \(1\le r<\beta_j\), into the matrix
\(E_{\mathrm{nh}}\in\Q^{n\times(n-m)}\), using
the same ordering as the nonterminal columns.

Since \(B_\beta=[e_{1,1},\ldots,e_{m,1}]\),
the matrix \([E_{\mathrm{nh}},B_\beta]\) is
nonsingular. Collecting the transformed
nonterminal columns first and the terminal
columns afterward, the preceding column
relations give
\[
M(z)\sim_{\mathrm u}
[E_{\mathrm{nh}},B_\beta]
\begin{bmatrix}
-I_{n-m}&0\\
K(z)&D_\beta+LN_\beta
\end{bmatrix},
\]
where the column of \(K(z)\) indexed by
\((j,r)\), \(r<\beta_j\), is
\(
K_{(j,r)}(z)
=z^r\varepsilon_j+
\sum_{s=1}^{r}z^{r-s}\ell_{j,s}.
\)

As \([E_{\mathrm{nh}},B_\beta]\) is a constant
nonsingular matrix, premultiplication by its
inverse is unimodular. Hence
\[
M(z)\sim_{\mathrm u}
\begin{bmatrix}
-I_{n-m}&0\\
K(z)&D_\beta+LN_\beta
\end{bmatrix}.
\]
The lower-left block can then be eliminated
using the unit block \(-I_{n-m}\), yielding
\(
M(z)\sim_{\mathrm u}
\diag(I_{n-m},D_\beta+LN_\beta).
\)
The identity block contributes only unit
Smith invariant factors, proving the claim.
% Now permute the rows to place the non-head
% coordinates first, and the columns to place
% the nonterminal columns first. Since
% \(B_\beta\ell_{j,r}\) belongs to the span
% of the chain-head coordinates, the resulting
% matrix has the block form
% \[
% \begin{bmatrix}
% -I_{n-m}&0\\
% K&D_\beta+LN_\beta
% \end{bmatrix},
% \]
% where \(K\) collects the remaining head-coordinate
% coefficients.

% Adding suitable polynomial multiples of the first
% \(n-m\) rows to the last \(m\) rows eliminates \(K\).
% Multiplying the first \(n-m\) rows by \(-1\)
% then gives
% \[
% M(z)\sim_{\mathrm u}
% \operatorname{diag}
% \bigl(I_{n-m},D_\beta+LN_\beta\bigr).
% \]
% All transformations are unimodular. Since the
% identity block contributes only unit Smith invariant
% factors, the two polynomial matrices have the same
% nonconstant Smith invariant factors.
\end{proof}

Set
\(
 \widehat A=A_\beta-B_\beta L.
\)
By Lemma~\ref{lem:feedback} and \eqref{eq:key}, \(zI-\widehat A\) has the same nonconstant invariant factors as \(C^\star\), hence as \(zI-A_0\). Therefore \(A_0\) and \(\widehat A\) are similar. The rational canonical form, also called the Frobenius form, associated with
\(c_1,\ldots,c_q\) is the block diagonal matrix
of their companion matrices.
For a monic polynomial
\(f(z)=z^d+a_{d-1}z^{d-1}+\cdots+a_0\), its
companion matrix has ones on the subdiagonal and
last column \((-a_0,\ldots,-a_{d-1})^\top\),
with all other entries zero.
We compute nonsingular rational matrices \(P_0,P_1\)
that transform \(A_0\) and \(\widehat A\) to
the same rational canonical form \(F\).
\[
 A_0=P_0FP_0^{-1},
 \qquad
 \widehat A=P_1FP_1^{-1},
\]
and set
\begin{equation}\label{eq:T}
 T=P_0P_1^{-1},
 \qquad
 A_0T=T\widehat A.
\end{equation}
The invariant factors and rational canonical forms,
together with the transformation matrices $P_0,P_1$,
can be computed deterministically using polynomially
many field operations \cite{Storjohann2001}.

The last ingredient is the following elementary reachability identity.

\begin{lemma}[Static feedback preserves every truncated reachable subspace]\label{lem:filtration}
For compatible matrices \(F,G,L\) and every \(t\ge1\),
\begin{equation}\label{eq:feedbackspace}
 \im\mathcal C_t(F-GL,G)=\im\mathcal C_t(F,G).
\end{equation}
\end{lemma}

\begin{proof}
Use the reachable subspace
\(\mathcal R_t(F,G)=\im\mathcal C_t(F,G)\).
We first show \(\mathcal R_t(F-GL,G)\subseteq\mathcal R_t(F,G)\). If \(v\in\mathcal R_j(F,G)\), then
\(
 v=Ga_0+FGa_1+\cdots+F^{j-1}Ga_{j-1}
\)
for suitable coefficient vectors \(a_i\). Hence
\(
 Fv\in\mathcal R_{j+1}(F,G).
\)
Also \(Lv\) is an input-space vector, so
\(
 G(Lv)\in\im G\subseteq\mathcal R_{j+1}(F,G).
\)
Therefore
\(
 (F-GL)v=Fv-G(Lv)\in\mathcal R_{j+1}(F,G).
\)
Starting from \(\im G=\mathcal R_1(F,G)\), induction gives
\[
 \im\bigl((F-GL)^rG\bigr)\subseteq\mathcal R_{r+1}(F,G),
 \qquad r=0,\ldots,t-1,
\]
and proves the first containment. For the reverse containment, set \(\widetilde F=F-GL\). Then \(F=\widetilde F+GL\), and the same argument with \(F\) and \(\widetilde F\) interchanged gives
\(
\mathcal R_t(F,G)\subseteq\mathcal R_t(\widetilde F,G)
\).
\end{proof}

Now define
\(
 B_0=TB_\beta.\)
By \(A_0T=T\widehat A\) and \(B_0=TB_\beta\),
we have
\(
\mathcal C_k(A_0,B_0)
=T\mathcal C_k(\widehat A,B_\beta).
\)
Since \(T\) is nonsingular, their ranks are equal.
Using \eqref{eq:T}, Lemma~\ref{lem:filtration}, and \eqref{eq:brunrank},
\begin{equation}\label{eq:certificate}
\begin{aligned}
 \rank\mathcal C_k(A_0,B_0)
 &=\rank\mathcal C_k(\widehat A,B_\beta)\\
 &=\rank\mathcal C_k(A_\beta,B_\beta)\\
 &=\sum_{j=1}^m\min\{k,\beta_j\}=n,
\end{aligned}
\end{equation}
because every balanced index satisfies \(\beta_j\le\ceil{n/m}\le k\). Let \(\Bbar\) be the pattern obtained by placing
stars at the nonzero positions of \(B_0\).
By Lemma~\ref{lem:lifting}, this pattern is feasible.

\begin{algorithm}[t]
\caption{Construction of an optimal non-dedicated input pattern}\label{alg:free}
\begin{algorithmic}[1]
\REQUIRE Independent-parameter state pattern \(\Abar\); index bound \(1\le k\le n\).
\ENSURE An optimal input pattern \(\Bbar\) and a rational full-rank witness \((A_0,B_0)\).
\STATE Compute a maximum matching of the state bipartite graph and its size \(r_A\).
\STATE Set \(m=\max\{n-r_A,\ceil{n/k}\}\).
\STATE Construct \(A_0\) by Lemma~\ref{lem:witness} and compute its nonconstant invariant factors.
\STATE Form the balanced vector \(\beta\) and initialize \(C^{(0)}\) by \eqref{eq:Cinit}.
\WHILE{the largest and smallest column degrees differ by at least two}
\STATE Apply Lemma~\ref{lem:transfer} to a
largest-degree column and a smallest-degree column.
\ENDWHILE
\STATE Simultaneously permute rows and columns to
order the column degrees as $\beta$, and denote
the resulting matrix by $C^\star$.
\STATE Form \((A_\beta,B_\beta)\), compute \(L\) from \eqref{eq:columnexpansion}--\eqref{eq:Ldef}, and set \(\widehat A=A_\beta-B_\beta L\).
\STATE Compute \(T\) from common rational canonical forms as in \eqref{eq:T}.
\STATE Set \(B_0=TB_\beta\), and form \(\Bbar\)
by placing stars at the nonzero positions of \(B_0\).
\STATE Verify a full-order nonzero minor of \(\mathcal C_k(A_0,B_0)\).
\RETURN \(\Bbar\) and the numerical certificate \((A_0,B_0)\).
\end{algorithmic}
\end{algorithm}

\begin{theorem}[Constructive guarantee]\label{thm:algorithm}
Algorithm~\ref{alg:free} returns an input pattern with exactly \(m_{\rm nd}(\Abar,k)\) nonzero columns and a rational numerical witness satisfying \(\rank\mathcal C_k(A_0,B_0)=n\). The construction uses polynomially many exact field operations.
\end{theorem}

\begin{proof}
Correctness follows from \eqref{eq:certificate}
and Theorem~\ref{thm:free}.
Maximum matching and the path--cycle decomposition
take polynomial time.
To bound the number of degree transfers, recall that
the column degrees are nonnegative integers satisfying
$\sum_{j=1}^m r_j=n$.
Each iteration selects two columns with
$r_j-r_i\ge2$ and replaces their degrees by
$r_i+1$ and $r_j-1$, respectively.
The sum of squared column degrees therefore decreases by
$r_i^2+r_j^2-(r_i+1)^2-(r_j-1)^2
=2(r_j-r_i-1)\ge2$.
Since
$0\le\sum_{j=1}^m r_j^2
\le(\sum_{j=1}^m r_j)^2=n^2$,
the loop performs at most $\floor{n^2/2}=O(n^2)$
iterations.

Each transfer uses the polynomial row and column
operations in Lemma~\ref{lem:transfer}, followed by
a constant nonsingular row normalization.
The matrices have order at most $n$, and their
polynomial degrees remain at most $n$.
Consequently, each transfer requires polynomially
many exact rational field operations.

The rational canonical forms and their transformation
matrices can be computed deterministically using
polynomially many field operations
\cite{Storjohann2001}.
Coefficient extraction, constant matrix inversions,
and the final exact rank test also require
polynomially many field operations.
Combining these bounds proves the claimed
arithmetic complexity.
\end{proof}

\begin{remark}[Arithmetic model]
The operation count in Theorem~\ref{thm:algorithm} treats exact rational field operations as unit-cost operations. Repeated normalizations can increase coefficient bit lengths; no polynomial Turing bit-complexity bound for this particular implementation is asserted here. In addition, the similarity transformation may make \(B_0\) dense. Therefore the at-most-\(n\) sparsity existence result in Theorem~\ref{thm:free} is not an output guarantee of Algorithm~\ref{alg:free}.
\end{remark}

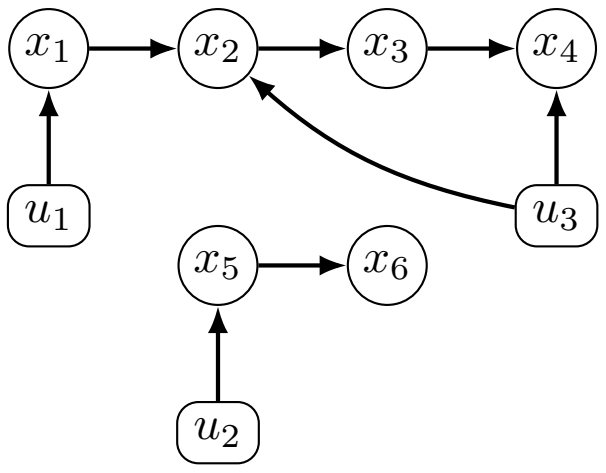
\begin{figure}[t]
\centering
\begin{tikzpicture}[
 state/.style={circle,draw,minimum size=5.8mm,inner sep=0pt},
 input/.style={rectangle,draw,rounded corners,
 minimum width=6mm,minimum height=4.5mm},
 arr/.style={-{Latex[length=1.8mm]},thick},
 node distance=6.5mm and 6.5mm,
 scale=.9,transform shape]
\node[state] (x1) {$x_1$};
\node[state,right=of x1] (x2) {$x_2$};
\node[state,right=of x2] (x3) {$x_3$};
\node[state,right=of x3] (x4) {$x_4$};
\draw[arr] (x1)--(x2);
\draw[arr] (x2)--(x3);
\draw[arr] (x3)--(x4);

\node[state,below=10mm of x2] (x5) {$x_5$};
\node[state,right=of x5] (x6) {$x_6$};
\draw[arr] (x5)--(x6);

\node[input,below=7mm of x1] (u1) {$u_1$};
\node[input,below=7mm of x5] (u2) {$u_2$};
\node[input,below=7mm of x4] (u3) {$u_3$};
\draw[arr] (u1)--(x1);
\draw[arr] (u2)--(x5);
\draw[arr] (u3) to[bend left=15] (x2);
\draw[arr] (u3)--(x4);
\end{tikzpicture}
\caption{Six-state example with three optimal input channels.
The third channel acts on both \(x_2\) and \(x_4\).}
\label{fig:six}
\end{figure}

\begin{example}[A six-state illustration of the construction]
\label{ex:six-state}
Consider the state pattern whose selected matching edges form
the two directed paths
\begin{equation}\label{eq:sixpaths}
 x_1\to x_2\to x_3\to x_4,
 \qquad
 x_5\to x_6,
\end{equation}
with no additional state edges. Assign numerical weight one
to all four state edges and zero to the remaining entries.
The resulting realization \(A_0\) satisfies
\begin{align*}
     &A_0e_1=e_2,\quad A_0e_2=e_3,\quad
 A_0e_3=e_4,\\&\ A_0e_4=0,\quad
 A_0e_5=e_6,\quad A_0e_6=0.
\end{align*}
Thus \(n=6\), \(r_A=4\), and the nonconstant invariant
factors of \(zI-A_0\) are \(z^4,z^2\).
For \(k=2\), Theorem~\ref{thm:free} gives
\(
 m_{\rm nd}
 =\max\left\{6-4,\left\lceil\frac{6}{2}\right\rceil\right\}
 =3.
\)

The initial polynomial matrix is therefore
\(
 C^{(0)}(z)=\operatorname{diag}(z^4,z^2,1).
\)
Applying Lemma~\ref{lem:transfer} twice, with the
corresponding constant leading-coefficient normalizations,
balances the column degrees to \((2,2,2)\). One possible
sequence is
\begin{equation*}
\begin{aligned}
 C^{(1)}(z)
 &=
 \begin{bmatrix}
 z^3&0&-1\\
 0&z^2&0\\
 0&0&z
 \end{bmatrix},~
 C^\star(z)
 =
 \begin{bmatrix}
 z^2&0&-z\\
 0&z^2&0\\
 z&0&z^2-1
 \end{bmatrix}.
\end{aligned}
\end{equation*}

The resulting balanced controllability indices are
\(\beta=(2,2,2)\). Accordingly, choose the three
length-two Brunovsk\'y chains
\[ e_{j,1}\longmapsto e_{j,2}\longmapsto 0,
 ~ j=1,2,3,
\]
with
\(
 B_\beta=[e_{1,1},e_{2,1},e_{3,1}]
 =[e_1,e_3,e_5].
\)
In particular,
\(
 \operatorname{rank}
 [B_\beta,A_\beta B_\beta]
 =
 \operatorname{rank}
 [e_1,e_3,e_5,e_2,e_4,e_6]
 =6.
\)

To obtain the feedback matrix \(L\), expand the columns of
\(C^\star(z)\) in the form
\(
 C_j^\star(z)
 =z^2\varepsilon_j+\ell_{j,1}z+\ell_{j,2}.
\)
Reading off the coefficients gives
\(\ell_{1,1}=\varepsilon_3,~
 \ell_{1,2}=0,~ \ell_{2,1}=\ell_{2,2}=0,\ell_{3,1}=-\varepsilon_1,~
 \ell_{3,2}=-\varepsilon_3.
\)
Using \(Le_{j,r}=\ell_{j,r}\), we obtain
\begin{equation}\label{eq:six-L}
 L=
 \begin{bmatrix}
 0&0&0&0&-1&0\\
 0&0&0&0&0&0\\
 1&0&0&0&0&-1
 \end{bmatrix}.
\end{equation}
Consequently, \(C^\star=D_\beta+LN_\beta\), as required.

Set \(\widehat A=A_\beta-B_\beta L\).
A rational similarity transformation obtained from a common
rational canonical form of \(A_0\) and \(\widehat A\) is
\(
 T=[e_1,-e_4,e_5,e_6,-e_2-e_4,-e_1-e_3],
 ~ \det T=-1,
\)
which satisfies \(A_0T=T\widehat A\).
The corresponding input matrix in the original state
coordinates is therefore
\begin{equation}\label{eq:sixB}
 \begin{aligned}
 B_0=TB_\beta
 =[Te_1,Te_3,Te_5]=[e_1,e_5,-e_2-e_4].
 \end{aligned}
\end{equation}

Finally, since
\(
 A_0B_0=[e_2,e_6,-e_3],
\)
we have
\(
 \det[B_0,A_0B_0]=1.
\)
Hence
\(
 \operatorname{rank}\mathcal C_2(A_0,B_0)=6,
\)
showing that three input channels are sufficient and,
by Theorem~\ref{thm:free}, optimal. The resulting input
pattern has four input-state connections, since the
third channel acts on both \(x_2\) and \(x_4\).
The corresponding state and input pattern is shown
in Fig.~\ref{fig:six}.
\end{example}

\section{Dedicated Input Selection}\label{sec:dedicated}

We now restrict each input channel to actuate exactly
one state. The optimal non-dedicated value in
Theorem~\ref{thm:free} remains a lower bound, but
it need not be attainable under this restriction.
We first establish polynomial-time solvability for
\(k=1\) and \(k=2\) directly from the rank of the
truncated controllability matrix, without relying
on any graph-theoretic characterization of the
finite-step structural controllability index.
For \(k\ge3\), we give independent hardness proofs
to address the gap identified in
Remark~\ref{rem:hardness-gap}.

\subsection{One and two steps}
Let \(G_u(\Abar)\) be the simple undirected graph on \([n]\) in which \(\{i,j\}\), \(i\ne j\), is an edge if at least one of \(\Abar_{ij}\) and \(\Abar_{ji}\) is a star. Self-loops are omitted. Let \(\nu(G_u)\) denote its maximum matching size.

\begin{proposition}[Dedicated design for \(k=1,2\)]\label{prop:two}
For every independent-parameter state pattern,
\begin{equation}\label{eq:two}
 m_{\rm d}(\Abar,1)=n,
 \qquad
 m_{\rm d}(\Abar,2)=n-\nu(G_u(\Abar)).
\end{equation}
Hence an optimal two-step dedicated input set is computable in polynomial time by an undirected maximum matching.
\end{proposition}

\begin{proof}
For \(k=1\), \(\mathcal C_1(A,E_J)=E_J\), so full row rank requires \(J=[n]\).

For index sets \(R,J\subseteq[n]\), \(A_{R,J}\)
denotes the submatrix with rows in \(R\)
and columns in \(J\). For \(k=2\), set \(R=[n]\setminus J\). Reorder the state rows so that rows in \(J\) appear first. Since the first block of the truncated controllability matrix is \(E_J\), elementary elimination using these columns gives the exact identity
\begin{equation}\label{eq:twoidentity}
 \rank[E_J,AE_J]
 =|J|+\rank A_{R,J}.
\end{equation}
Therefore generic full row rank is equivalent to
\(
 \grank\Abar_{R,J}=|R|.
\)
This requires a bipartite matching in \(\Abar_{R,J}\) that is incident to every row vertex in \(R\). Because \(J\cap R=\varnothing\), the \(|R|\) directed edges used by such a matching have pairwise disjoint endpoints in \(G_u\). Consequently
\(
 |R|=n-|J|\le\nu(G_u),
\)
which gives \(|J|\ge n-\nu(G_u)\).

Conversely, let
\(
\mathcal M=\{\{u_1,v_1\},\ldots,\{u_s,v_s\}\}
\)
be a maximum matching of \(G_u\), where
\(s=\nu(G_u)\). Since each undirected edge
corresponds to at least one directed edge in
the state digraph, choose an available orientation
\(t_i\to h_i\) for each matched pair, where
\(t_i\) and \(h_i\) denote its tail and head,
respectively.
Set
\(
R=\{h_1,\ldots,h_s\},
~
J=[n]\setminus R.
\)
Since the matching edges are vertex-disjoint,
all the tail vertices \(t_i\) belong to \(J\),
and all the head vertices \(h_i\) belong to \(R\).
Moreover, each selected directed edge
\(t_i\to h_i\) corresponds to a free entry
\(\bar A_{h_i,t_i}=*\) in \(\bar A_{R,J}\).

As the matched pairs have disjoint endpoints,
these \(s\) entries lie in distinct rows and
distinct columns. They therefore form a
bipartite matching incident to all \(s=|R|\)
row vertices of \(\bar A_{R,J}\). Consequently,
\(
\grank\bar A_{R,J}=|R|=s.
\)
By \eqref{eq:twoidentity},
\[
\grank\mathcal C_2(\Abar,E_J)
=|J|+\grank\bar A_{R,J}
=|J|+|R|=n.
\]
Thus \(J\) is feasible. Since
\(
|J|=n-s=n-\nu(G_u),
\)
the lower bound is attained, proving the claim.
\end{proof}

% The formula for \(k=2\) is the input-side counterpart of the all-state-admissible specialization in \cite[Remark~1]{Dey2021}, where the optimum is written as the number of states minus the size of a maximum matching. The proof above is included because it follows directly from the truncated controllability matrix and does not use a general cactus/forest characterization of the structural index.

% \subsection{Membership in NP for fixed \(k\)}

% \begin{lemma}\label{lem:NP}
% For every fixed \(k\), Problem~\ref{prob:deddec} belongs to NP.
% \end{lemma}

% \begin{proof}
% A yes instance has an input set \(J\) and at least one nonzero \(n\times n\) minor polynomial \(P\) of \(\mathcal C_k(\Abar,E_J)\). Every selected column of the truncated controllability matrix has state-parameter degree at most \(k-1\), so the total degree of \(P\) is at most
% \(
%  D=n(k-1).
% \)
% A nonzero polynomial whose degree in each variable is at most \(D\) cannot vanish on the whole grid \(\{1,\ldots,D+1\}^N\); this follows by induction on the number of variables and the univariate root bound. Therefore there exists an integer realization of all \(N\le n^2\) free state parameters, with each value between \(1\) and \(D+1\), for which the minor is nonzero. The certificate consists of \(J\) and these integer values. For fixed \(k\), the certificate has polynomial bit length, and the corresponding integer truncated controllability matrix and its rank can be computed in polynomial bit time.
% \end{proof}

\subsection{Three steps: reduction from three-dimensional matching}\label{subsec:three}
We now prove hardness directly in controllability form. An instance of three-dimensional matching (3DM) consists of three disjoint sets \(X,Y,Z\), each of size \(q\), and a set of triples
\(
 \cT\subseteq X\times Y\times Z,
~ |\cT|=M.
\)
The question is whether there is a subset of \(q\) triples that covers every element of \(X\cup Y\cup Z\) exactly once. This problem is NP-complete \cite{Karp1972}. If an element of \(X\) occurs in no triple, the 3DM instance is immediately a no instance, so assume every \(x\in X\) occurs at least once.  

\paragraph*{Construction}
Create one state for every \(y\in Y\) and \(z\in Z\). For each triple
\(
 a=(x,y,z)\in\cT
\), create one triple state \(s_a\) and the directed edges
\(
 s_a\to y,~
 s_a\to z.
\)
For each \(x\in X\), let
\[
 \cT_x=\{a\in\cT:\text{the first coordinate of }a\text{ is }x\}.
\]
Choose an arbitrary undirected tree on the vertices \(\cT_x\). This is an auxiliary tree used only to specify which system gadgets are introduced; its tree edges are not state-graph edges. For every auxiliary tree edge
\(
 g=\{a,a'\}
\), create two private states \(a_g,b_g\) and add
\begin{equation}\label{eq:gadget3input}
 b_g\to a_g,
 \qquad
 a_g\to s_a,
 \qquad
 a_g\to s_{a'}.
\end{equation}
Give every state an independent self-loop and add no other edges.

If \(|\cT_x|=r_x\), its auxiliary tree has \(r_x-1\) edges. Therefore the total number of auxiliary tree edges is
\begin{equation}\label{eq:E3}
 E=\sum_{x\in X}(|\cT_x|-1)=M-q.
\end{equation}
The state dimension and input budget are
\begin{equation}\label{eq:budget3}
 n=2q+M+2E=3M,
 \qquad
 b=M.
\end{equation}
The construction is polynomial. After self-loops are deleted, every edge is oriented from a private terminal \(b_g\) toward triple states and then toward element states, so the state graph is acyclic.

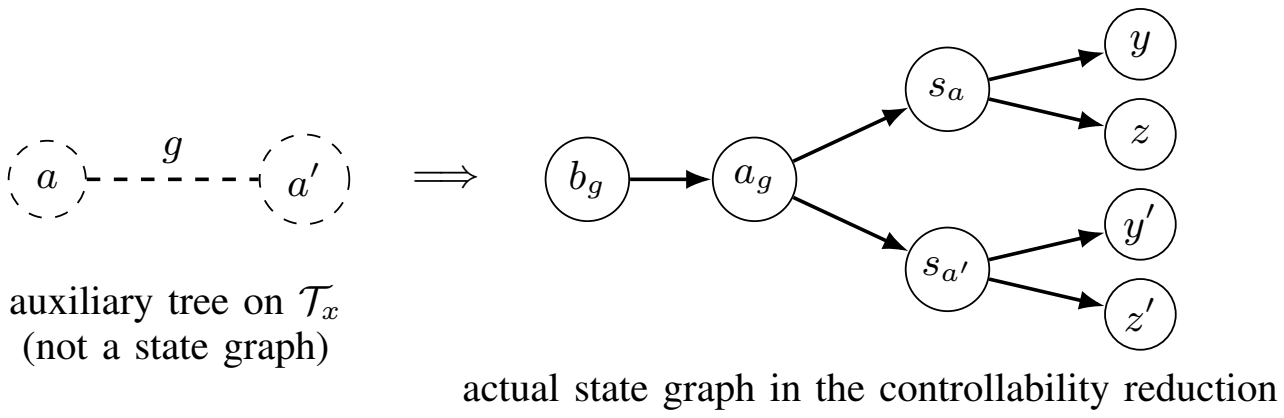
\begin{figure}[!t]
\centering
\resizebox{0.97\columnwidth}{!}{%
\begin{tikzpicture}[
 aux/.style={circle,draw,dashed,minimum size=6mm},
 state/.style={circle,draw,minimum size=6.5mm,inner sep=0pt},
 smallstate/.style={circle,draw,minimum size=5.5mm,inner sep=0pt},
 arr/.style={-{Latex[length=2mm]},thick},
 every node/.style={font=\small}]

% Auxiliary tree
\node[aux] (t1) at (0,1.1) {$a$};
\node[aux] (t2) at (2.0,1.1) {$a'$};
\draw[dashed,thick] (t1)--node[above] {$g$}(t2);

\node[align=center] at (1,-.05)
{auxiliary tree on $\mathcal T_x$\\
(not a state graph)};

% Arrow implication
\node at (3.1,1.1) {$\Longrightarrow$};

% Actual state-graph gadget
\node[state] (b) at (4.2,1.1) {$b_g$};
\node[state] (ag) at (5.5,1.1) {$a_g$};
\node[state] (sa) at (7.0,1.8) {$s_a$};
\node[state] (sap) at (7.0,.4) {$s_{a'}$};

\draw[arr] (b)--(ag);
\draw[arr] (ag)--(sa);
\draw[arr] (ag)--(sap);

% Element states
\node[smallstate] (y) at (8.5,2.15) {$y$};
\node[smallstate] (z) at (8.5,1.45) {$z$};
\node[smallstate] (yp) at (8.5,.75) {$y'$};
\node[smallstate] (zp) at (8.5,.05) {$z'$};

\draw[arr] (sa)--(y);
\draw[arr] (sa)--(z);
\draw[arr] (sap)--(yp);
\draw[arr] (sap)--(zp);

\node[align=center] at (6.4,-.55)
{actual state graph in the controllability reduction};

\end{tikzpicture}%
}
\caption{Three-step reduction. The dashed auxiliary tree is only a bookkeeping device. Each auxiliary tree edge creates two private states and the actual directed gadget
$b_g\to a_g\to\{s_a,s_{a'}\}$.
A triple state $s_a$ corresponding to $a=(x,y,z)$ points to the two element states $y,z$. Self-loops, present at every state, are omitted from the drawing.}
\label{fig:3dmgadget}
\end{figure}

Figure~\ref{fig:3dmgadget} separates the auxiliary tree from the actual state graph. This distinction is important: an auxiliary edge \(g=\{a,a'\}\) merely instructs us to create the private states \(a_g,b_g\) and the three directed state edges in \eqref{eq:gadget3input}.

\paragraph*{Forced inputs and the quotient space}
Let \(\theta\) collect the independent parameters
of the constructed state pattern, and set
\(\F=\R(\theta)\), the field of rational functions
in \(\theta\).
In symbolic arguments, spans and ranks are taken over \(\F\);
for numerical realizations, the corresponding subspaces are taken over \(\R\).
The rank over \(\F\) equals the generic rank of
the corresponding parameter-dependent matrix. Every \(b_g\) must be directly actuated. Indeed, \(b_g\) has no incoming non-self-loop state edge; if no dedicated input is placed at \(b_g\), then the \(b_g\)-row of every block in \(\mathcal C_3\) is zero.

Fix an auxiliary tree edge \(g=\{a,a'\}\). Write
\(
 A_{a_g,b_g}=r_g,~
 A_{s_a,a_g}=p_g,~A_{s_{a'},a_g}=p'_g,
\)
and denote the self-loop parameters of \(b_g,a_g\) by \(\delta_g,\alpha_g\), respectively. Define
\begin{equation}\label{eq:Rg}
 R_g=p_g\ee_{s_a}+p'_g\ee_{s_{a'}}.
\end{equation}
Direct multiplication gives
\begin{align}
 A\ee_{b_g}
 &=\delta_g\ee_{b_g}+r_g\ee_{a_g},\label{eq:Ab}\\
 A^2\ee_{b_g}
 &=\delta_g^2\ee_{b_g}
 +r_g(\delta_g+\alpha_g)\ee_{a_g}
 +r_gR_g.\label{eq:A2b}
\end{align}
Since \(r_g\ne0\) in \(\F\), the three columns supplied by the forced input at \(b_g\) span
\(
 \spanop_{\F}\{\ee_{b_g},\ee_{a_g},R_g\}.
\)
They contain no \(Y\)- or \(Z\)-element direction: every path from \(b_g\) to an element state has three non-self-loop edges, whereas \(\mathcal C_3\) contains only the powers \(A^0,A^1,A^2\).

The vectors \(R_g\) have a simple role inside each group \(\cT_x\).
For subspaces \(W\subseteq V\), the quotient
\(V/W\) identifies vectors whose difference
lies in \(W\).
We write \([v]_W=v+W\) for the class of \(v\).
In particular,
\(\dim(V/W)=\dim V-\dim W\).
\begin{lemma}[Auxiliary-tree directions]\label{lem:tree}
Fix \(x\in X\) and let
\(
 V_x=\spanop\{\ee_{s_a}:a\in\cT_x\}.
\)
The \(|\cT_x|-1\) vectors \(R_g\) associated with the auxiliary tree on \(\cT_x\) are linearly independent. Hence, if
\(
 W_x=\spanop\{R_g:g\text{ is a tree edge of }\cT_x\},
\)
then
\(
 \dim(V_x/W_x)=1.
\)
Moreover, every coordinate vector \(\ee_{s_a}\), \(a\in\cT_x\), has a nonzero image in this one-dimensional quotient.
\end{lemma}

\begin{proof}
Let \(r=|\cT_x|\). Root the auxiliary tree
at a vertex \(a_1\), and label the remaining
vertices \(a_2,\ldots,a_r\) so that the parent
of each \(a_i\), \(i\ge2\), has a smaller index.

Denote the parent of \(a_i\) by \(a_{\pi(i)}\).
For the tree edge \(g_i\) joining \(a_{\pi(i)}\)
and \(a_i\), write
\(
R_{g_i}
=\alpha_i\ee_{s_{a_{\pi(i)}}}
+\gamma_i\ee_{s_{a_i}},
~ i=2,\ldots,r,
\)
where \(\alpha_i,\gamma_i\in\F\) are nonzero.

Consider the \(r\times(r-1)\) matrix whose
columns are \(R_{g_2},\ldots,R_{g_r}\),
expressed in the basis
\(\ee_{s_{a_1}},\ldots,\ee_{s_{a_r}}\).
After deleting the row corresponding to
the root \(a_1\), the resulting square matrix
is upper triangular with diagonal entries
\(\gamma_2,\ldots,\gamma_r\). Its determinant is
\(
\prod_{i=2}^r\gamma_i\ne0.
\)
Hence the \(r-1\) vectors \(R_{g_i}\) are
linearly independent, and
\(
\dim(V_x/W_x)=r-(r-1)=1.
\)

Next, let
\(\bar e_i=\ee_{s_{a_i}}+W_x\)
denote the image of \(\ee_{s_{a_i}}\)
in the quotient space. Since \(R_{g_i}\in W_x\),
we have
\(
\alpha_i\bar e_{\pi(i)}
+\gamma_i\bar e_i=0,
\)
and therefore
\(
\bar e_i
=-\frac{\alpha_i}{\gamma_i}
\bar e_{\pi(i)},
~i=2,\ldots,r.
\)
Repeated substitution along the unique path
from \(a_1\) to \(a_i\) expresses every
\(\bar e_i\) as a nonzero scalar multiple
of \(\bar e_1\).
Since the quotient has dimension one and
is spanned by these images, necessarily
\(\bar e_1\ne0\). Hence
\(
\bar e_i\ne0,~ i=1,\ldots,r,
\)
which proves the claim.
\end{proof}

Let \(U_B\) be the subspace spanned by all columns generated in three steps by the forced inputs \(b_g\). The private coordinate directions are disjoint across different auxiliary edges, and Lemma~\ref{lem:tree} gives independence of the relation directions. Therefore
\begin{equation}\label{eq:quotient3}
 \dim U_B=3E,
 \qquad
 \dim(\F^n/U_B)=3q.
\end{equation}
In \(\F^n/U_B\), write \([v]=v+U_B\). A convenient basis of the quotient consists of
\begin{equation}\label{eq:quotbasis}
 \{f_x:x\in X\}
 \cup\{[\ee_y]:y\in Y\}
 \cup\{[\ee_z]:z\in Z\},
\end{equation}
where \(f_x\) spans the one-dimensional image of \(V_x\) in \(\F^n/U_B\).
When describing quotient coordinates below, we may omit brackets around the element-coordinate vectors and column representatives. A subspace $V$ is $A$-invariant if $AV\subseteq V$.
Each quotient column means the class of the corresponding column, without assuming that \(U_B\) is \(A\)-invariant.
For every \(a\in\cT_x\), there is a nonzero scalar \(c_a\) such that
\(
 [\ee_{s_a}]=c_af_x.
\)

% This quotient is simply a bookkeeping device: no state is removed from the system. It records which independent directions remain to be supplied after the forced inputs have already generated \(U_B\).

\begin{theorem}[Three-step dedicated input selection]
\label{thm:three}
Problem~\ref{prob:deddec} is NP-hard for the
fixed bound \(k=3\). This remains true when
every state is an admissible actuator location,
every state has an independent self-loop, and
deleting the self-loops leaves a directed
acyclic graph.
\end{theorem}

\begin{proof}
We prove that the 3DM instance admits a perfect
matching if and only if the constructed system
admits a dedicated input set \(J\) satisfying
\[
|J|\le M,\qquad
\grank\mathcal C_3(\Abar,E_J)=n=3M.
\]

\noindent\textbf{Necessity.}
Suppose that the constructed system admits
at most \(M\) dedicated inputs with generic
full row rank in three steps.

Every private state \(b_g\) must be directly
actuated, since it has no incoming non-self-loop
edge. Thus, the \(E=M-q\) forced inputs are
unavoidable, leaving at most \(q\) additional
inputs.

By \eqref{eq:quotient3}, the forced inputs span
a subspace \(U_B\) of dimension \(3E\), and the
remaining quotient has dimension
\(
\dim(\F^n/U_B)=3q.
\)
Hence, the additional inputs must generate
all \(3q\) quotient dimensions.

An input at an element state \(y\) or \(z\)
contributes at most one quotient direction,
since its columns of the controllability matrix are scalar multiples
of its coordinate vector.
Similarly, an input at a private state \(a_g\)
contributes at most one quotient direction,
because
\(
\ee_{a_g}\in U_B,~
A\ee_{a_g}
=\alpha_g\ee_{a_g}+R_g\in U_B.
\)
Thus, only its third column of the controllability matrix can
contribute a new quotient direction.
Since each input generates at most three
columns of the controllability matrix, and only an input placed
at a state \(s_a\), \(a\in\cT\), can contribute
three independent quotient directions,
all the remaining \(q\) inputs must be
placed at states of this form.

Let \(\mathcal M\subseteq\cT\) be the
corresponding set of \(q\) selected triples.
For each \(a=(x,y,z)\in\mathcal M\), the
three quotient columns generated at \(s_a\)
are supported only on
\(
\{f_x,\ee_y,\ee_z\}.\)

If some element of \(X\), \(Y\), or \(Z\)
were absent from all selected triples,
its corresponding basis direction in
\eqref{eq:quotbasis} could not be generated.
This would contradict the requirement that
the selected inputs span the entire quotient.
Therefore, the \(q\) selected triples cover
all \(q\) elements of each of \(X,Y,Z\).
Since each selected triple contains one element
from each of \(X,Y,Z\), these \(q\) triples cover
every element exactly once.
Hence, \(\mathcal M\) is a perfect three-dimensional
matching.

\noindent\textbf{Sufficiency.}
Conversely, suppose that
\(\mathcal M\subseteq\cT\) is a perfect
3DM of size \(q\).

Select all \(E\) forced input states \(b_g\)
and the \(q\) triple states \(s_a\) with
\(a\in\mathcal M\). The total number
of inputs is
\(
E+q=(M-q)+q=M=b.
\)

To prove generic full row rank, we construct
a numerical realization. Assign weight one
to every non-self-loop edge, every private-state
self-loop, and every triple-state self-loop.
Assign pairwise distinct nonzero self-loop
values \(\lambda_v\) to the element states
\(v\in Y\cup Z\).

Under this realization, the auxiliary-tree
relations have unit coefficients. Choosing
a consistent basis \(f_x\) for each
one-dimensional quotient, we obtain
\(c_a\in\{1,-1\}\).

For each selected triple \(a=(x,y,z)\),
the three quotient columns
\(
\ee_{s_a},~
A\ee_{s_a},~
A^2\ee_{s_a}
\)
have the following coordinate matrix
with respect to \((f_x,\ee_y,\ee_z)\):
\begin{equation}\label{eq:block3}
\begin{bmatrix}
c_a&c_a&c_a\\
0&1&1+\lambda_y\\
0&1&1+\lambda_z
\end{bmatrix}.
\end{equation}
Its determinant is
\(
c_a(\lambda_z-\lambda_y)\ne0.
\)
Thus, each selected triple generates
three independent quotient directions.

Since \(\mathcal M\) is a perfect 3DM,
the corresponding triples use every
\(x\in X\), \(y\in Y\), and \(z\in Z\)
exactly once. Hence, the \(q\) nonsingular
blocks have disjoint quotient-coordinate
supports and together span all \(3q\)
quotient dimensions.

Combining these directions with the forced
subspace \(U_B\), we obtain
\(
\rank\mathcal C_3(A,E_J)
=3E+3q=3M=n.
\)
Therefore, the constructed numerical
realization is controllable within three
steps, which implies
\(
\grank\mathcal C_3(\Abar,E_J)=n.
\)
Hence, the constructed dedicated input
set is feasible.

The construction is polynomial in the size of
the 3DM instance, and the necessity and
sufficiency arguments establish
\(\cT\text{ has a perfect 3DM}
~\text{if and only if}~
\exists J,\ |J|\le M:
\grank\mathcal C_3(\Abar,E_J)=n.\)
Thus, 3DM admits a polynomial-time reduction
to Problem~\ref{prob:deddec}, proving NP-hardness.
\end{proof}

% \begin{corollary}[Hardness at the non-dedicated optimum for three steps]\label{cor:budget}
% For \(k=3\), deciding whether dedicated inputs can attain the minimum non-dedicated channel count \(m_{\rm nd}(\Abar,3)\) is NP-complete.
% \end{corollary}

% \begin{proof}
% Every state in the reduction has an independent self-loop, so \(\grank\Abar=n=3M\). By Theorem~\ref{thm:free},
% \[
%  m_{\rm nd}(\Abar,3)=\ceil{3M/3}=M,
% \]
% which is exactly the budget in Theorem~\ref{thm:three}.
% \end{proof}

\begin{example}[A nine-state instance of the three-step reduction]
\label{ex:3dm-nine}
Consider \(X=\{x_1,x_2\}\), \(Y=\{y_1,y_2\}\), and
\(Z=\{z_1,z_2\}\), with triples
\(
 a_1=(x_1,y_1,z_1),~
 a_2=(x_1,y_1,z_2),~
 a_3=(x_2,y_2,z_1).
\)
The auxiliary edge \(g_1=\{a_1,a_2\}\) yields
\(E=1\), \(n=9\), and \(b=3\).
Writing \(s_i=s_{a_i}\), the perfect matching
\(\{a_2,a_3\}\) gives
\(
 J=\{b_{g_1},s_2,s_3\}.
\)

Set every free entry of \(A\) to one, except
\(
 \lambda_{y_1}=1,~ \lambda_{y_2}=2,~
 \lambda_{z_1}=3,~ \lambda_{z_2}=4.
\)
The forced input generates three independent directions.
The two selected triple inputs yield quotient blocks
with nonzero determinants \(3c_{a_2}\) and \(c_{a_3}\).
Hence,
\(
 \rank\mathcal C_3(A,E_J)=3+6=9.
\)
The construction is shown in Fig.~\ref{fig:3dm-instance}.
\end{example}

\tikzset{
  paperstate/.style={
    circle,draw,
    minimum size=6.2mm,
    inner sep=0pt,
    line width=.45pt,
    font=\footnotesize
  },
  paperleaf/.style={
    paperstate,
    dashed
  },
  paperblueinput/.style={
    rectangle,draw,fill=blue!14,
    minimum width=8.2mm,
    minimum height=5.8mm,
    inner sep=.8pt,
    line width=.45pt,
    font=\footnotesize
  },
  papergrayinput/.style={
    paperblueinput,
    fill=gray!22
  },
  paperarr/.style={
    -{Latex[length=1.7mm]},
    line width=.7pt
  },
  paperedgelabel/.style={
    font=\scriptsize,
    fill=white,
    inner sep=.8pt
  }
}
\begin{figure}[t]
\centering
\begin{tikzpicture}[
  x=1cm,y=1cm
]

% One auxiliary-tree edge g_1={a_1,a_2},
% represented by its private gadget.
\node[paperstate] (bg) at (0,0) {$b_{g_1}$};
\node[paperstate] (ag) at (1.55,0) {$a_{g_1}$};

\node[paperstate] (s1) at (3.3,1.75) {$s_1$};
\node[paperstate] (s2) at (3.3,0) {$s_2$};

% s_3 belongs to a singleton auxiliary tree
% and is not attached to g_1.
\node[paperstate] (s3) at (3.3,-2.0) {$s_3$};

\node[paperstate] (y1) at (5.3,2.15) {$y_1$};
\node[paperstate] (z1) at (5.3,0.75) {$z_1$};
\node[paperstate] (z2) at (5.3,-0.55) {$z_2$};
\node[paperstate] (y2) at (5.3,-2.0) {$y_2$};

% Private gadget transitions.
\draw[paperarr]
  (bg)--node[paperedgelabel,above] {$r_{g_1}$}(ag);

\draw[paperarr]
  (ag)--node[paperedgelabel,above,sloped] {$p_{g_1}$}(s1);

\draw[paperarr]
  (ag)--node[paperedgelabel,below,sloped] {$p'_{g_1}$}(s2);

% Auxiliary-tree edge.
\draw[densely dashed,line width=.65pt] (s1)--(s2);

\node[paperedgelabel,anchor=west] at (2.12,2.42)
  {$g_1=\{a_1,a_2\}$};

% State-transition edges.
\draw[paperarr] (s1)--(y1);
\draw[paperarr] (s1)--(z1);

\draw[paperarr] (s2)--(y1);
\draw[paperarr] (s2)--(z2);

\draw[paperarr] (s3)--(y2);
\draw[paperarr] (s3)--(z1);

% Forced input.
\node[papergrayinput] (vg) at (-1.25,0) {$v_{g_1}$};
\draw[paperarr] (vg)--(bg);

% Selected inputs.
\node[paperblueinput] (v2) at (3.3,-1.05) {$v_2$};
\draw[paperarr] (v2)--(s2);

\node[paperblueinput] (v3) at (3.3,-3.1) {$v_3$};
\draw[paperarr] (v3)--(s3);

\end{tikzpicture}

\caption{The nine-state 3DM instance. The dashed link is the
auxiliary-tree edge $g_1=\{a_1,a_2\}$; its state-graph gadget
joins $s_1$ and $s_2$ through the private states $b_{g_1}$
and $a_{g_1}$; $s_3$ is a singleton auxiliary-tree vertex.
The gray input is forced, and the blue inputs select $a_2$
and $a_3$. Edge labels show the parameters of the private
gadget. All self-loops are omitted.}

\label{fig:3dm-instance}
\end{figure}
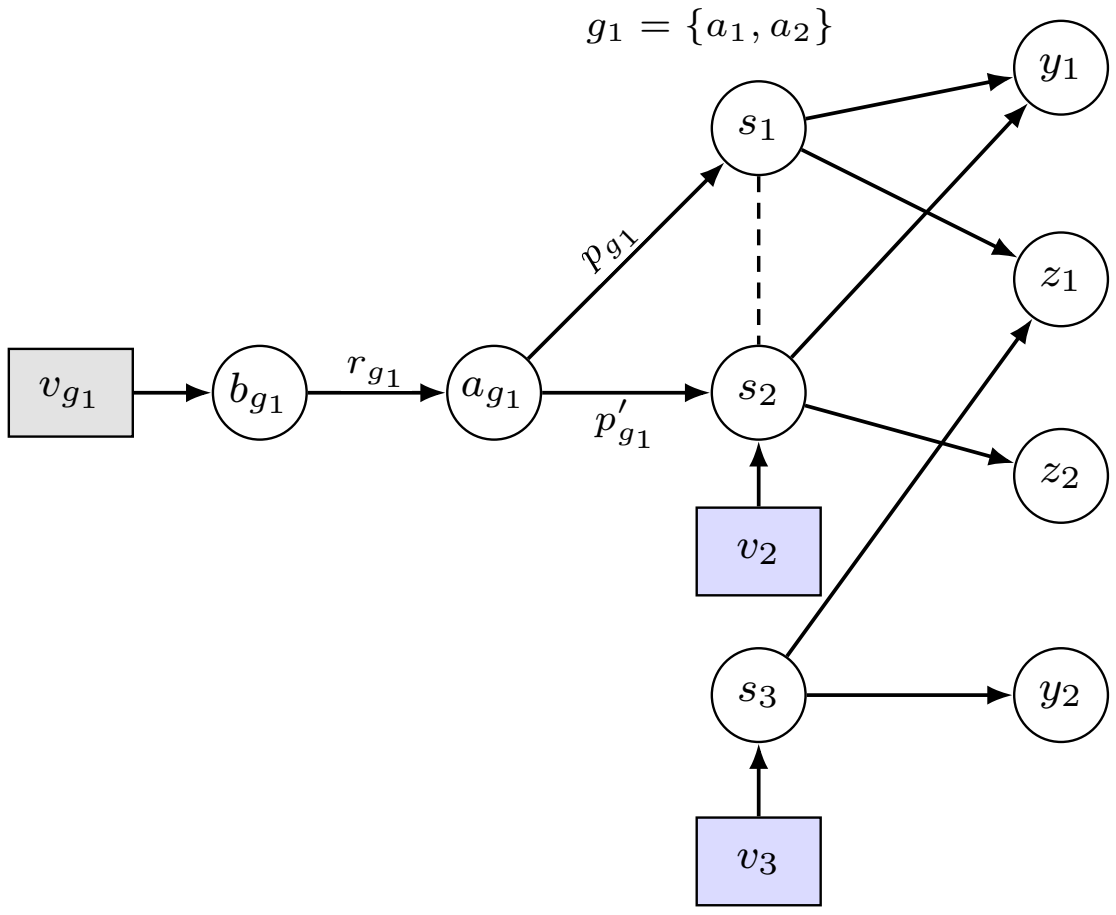

\subsection{Every fixed bound \(k\ge4\)}
\label{subsec:largerk}

Fix \(k\ge4\) and let \(h=k-1\ge3\).
We reduce from Exact Cover by \(h\)-Sets,
which is NP-complete for every fixed
\(h\ge3\) \cite{Szymanska2013}.
An instance consists of a universe \(U\)
with \(|U|=hq\) and a family
\(\mathcal S=\{S_1,\ldots,S_M\}\),
where \(|S_j|=h\) for every \(j\).
The question is whether \(q\) pairwise
disjoint sets from \(\mathcal S\) cover \(U\).

\paragraph*{Construction}

Create one element state for every \(u\in U\).
For each set \(S_j\), create private states
\(
s_j,d_{j,1},\ldots,d_{j,h}.
\)
Add the directed edges
\(
d_{j,h}\to d_{j,h-1}\to\cdots
\to d_{j,1}\to s_j,
~
s_j\to u,\quad u\in S_j.
\)
Give every state an independent self-loop,
and add no other edges. Set
\(
n=hq+(h+1)M,
~
b=M+q.
\)
Deleting self-loops leaves a directed acyclic graph.

\paragraph*{Forced inputs and the quotient space}

For this construction, work over \(\F=\R(\theta)\),
where \(\theta\) collects its independent state parameters.

Every terminal private state \(d_{j,h}\)
must be directly actuated, since it has no
incoming non-self-loop state edge. Otherwise,
its row in every block of the truncated
controllability matrix would be zero.
Moreover, the input at \(d_{j,h}\) generates
the private coordinate directions
\(
\ee_{d_{j,h}},\ee_{d_{j,h-1}},\ldots,
\ee_{d_{j,1}},\ee_{s_j}
\)
through the columns
\(
\ee_{d_{j,h}},\,
A\ee_{d_{j,h}},\ldots,
A^h\ee_{d_{j,h}}.
\)
Indeed, the first nonzero coefficient of each
successive private state is the product of the
corresponding chain-edge parameters. Hence,
the coefficient matrix on these \(h+1\)
private coordinates is triangular with
nonzero diagonal. No element state appears,
because reaching an element requires \(h+1\)
state transitions, whereas the largest power
in the truncated controllability matrix is
\(A^h\).

Thus, the \(M\) forced inputs span the entire
private-state subspace
\begin{equation}\label{eq:UD}
U_D=
\spanop\{
\ee_{d_{j,r}},\ee_{s_j}:
j\in[M],\ 1\le r\le h
\}.
\end{equation}
Consequently, the quotient space
\(\F^n/U_D\) consists precisely of the
\(hq\) element-state directions, and
\begin{equation}\label{eq:quotienth}
\dim(\F^n/U_D)=hq.
\end{equation}
Let \(\pi:\F^n\to\F^n/U_D\) be given by
\(\pi(v)=v+U_D\).

\begin{theorem}[Dedicated input selection for all fixed \(k\ge3\)]
\label{thm:hard}
For every fixed integer \(k\ge3\),
Problem~\ref{prob:deddec} is NP-hard.
The statement remains true when every state
is admissible, every state has an independent
self-loop, and deleting the self-loops leaves
a directed acyclic graph.
\end{theorem}

\begin{proof}
The case \(k=3\) is established in
Theorem~\ref{thm:three}.
We consider \(k\ge4\) and prove that the
Exact Cover instance admits an exact cover
if and only if the constructed system admits
a dedicated input set \(J\) satisfying
\(
|J|\le M+q,
~
\grank\mathcal C_{h+1}(\Abar,E_J)=n.
\)

\smallskip
\noindent\textbf{Necessity.}
Suppose that the constructed system admits
at most \(M+q\) dedicated inputs with generic
full row rank in \(h+1\) steps.

Every state \(d_{j,h}\) must be actuated.
Therefore, the \(M\) forced inputs leave
at most \(q\) additional inputs.

By \eqref{eq:UD} and \eqref{eq:quotienth},
the forced inputs already span \(U_D\),
while the remaining quotient space has
dimension \(hq\). Hence, the additional
inputs must generate all \(hq\) quotient
dimensions.

We examine the possible locations of these
additional inputs.
An input placed at a set state \(s_j\)
has its time-zero column in \(U_D\).
Its remaining \(h\) columns can contribute
at most \(h\) quotient dimensions, all
supported on
\(
\spanop\{\pi(\ee_u):u\in S_j\}.
\)
An input placed at a private state
\(d_{j,r}\), where \(1\le r<h\), cannot
reach an element state before \(r+1\)
transitions. Therefore,
\(
\pi(A^t\ee_{d_{j,r}})=0,
~ 0\le t\le r.
\)
Only the columns corresponding to
\(A^{r+1}\ee_{d_{j,r}},\ldots,
A^h\ee_{d_{j,r}}\) can contribute
quotient directions. Thus, such an input
contributes at most \(h-r<h\) dimensions.
Finally, an input placed at an element state
\(u\) contributes at most one quotient
direction, since \(u\) has no outgoing
non-self-loop edge.
Consequently, every additional input
contributes at most \(h\) quotient dimensions,
and only an input placed at a set state \(s_j\)
can attain this upper bound.
Since the quotient dimension is \(hq\)
and at most \(q\) additional inputs are
available, all these inputs must be placed
at exactly \(q\) distinct set states
\(s_j\).

Let \(\mathcal I\subseteq[M]\) denote their
indices. The quotient columns generated by
an input at \(s_j\) are supported only on
the element states in \(S_j\).
If some \(u\in U\) were not contained in
any selected set \(S_j\), then every quotient
column would have zero \(u\)-coordinate.
This would contradict the requirement that
the quotient space be fully spanned.
Therefore,
\(
U=\bigcup_{j\in\mathcal I}S_j.
\)
Since \(|\mathcal I|=q\) and every selected
set has \(h\) elements,
\(
\sum_{j\in\mathcal I}|S_j|
=hq=|U|.
\)
Hence, the selected sets are pairwise
disjoint and form an exact cover of \(U\).

\noindent\textbf{Sufficiency.}
Conversely, suppose that
\(S_{j_1},\ldots,S_{j_q}\) form an exact
cover of \(U\).
Select all \(M\) forced input states
\(d_{j,h}\) and the \(q\) set states
\(s_{j_1},\ldots,s_{j_q}\).
The total number of dedicated inputs is
\(M+q=b\).

Assign weight one to every non-self-loop
edge and every private-state and set-state
self-loop. Give the element states pairwise
distinct nonzero self-loop values
\(\lambda_u\), \(u\in U\).

For this numerical realization, \(U_D\) and \(\pi\)
are understood over \(\R\).

By the preceding argument, the forced
inputs generate the entire private-state
subspace \(U_D\). It remains to show that
the selected set-state inputs generate all
element-state directions modulo \(U_D\).

Write \(\bar e_u=\pi(\ee_u)\).
Fix a selected set \(S_j=\{u_1,\ldots,u_h\}\).
For \(1\le t\le h\), the coefficient of
\(\bar e_u\) in \(\pi(A^t\ee_{s_j})\) is
\(
P_{t-1}(\lambda_u)
=\sum_{a=0}^{t-1}\lambda_u^a,
~ u\in S_j.
\)
Indeed, the edge \(s_j\to u\) is traversed
exactly once. If the system takes \(a\)
self-loops at \(u\), it takes the remaining
\(t-1-a\) self-loops at \(s_j\).
Since the corresponding weights are
\(\lambda_u\) and \(1\), respectively,
this sequence of transitions contributes $\lambda_u^a$.
Summing over \(a=0,\ldots,t-1\) gives
\(
P_{t-1}(\lambda)
=\sum_{a=0}^{t-1}\lambda^a.
\)
Consequently,
\(
\pi(A^t\ee_{s_j})
=\sum_{u\in S_j}
P_{t-1}(\lambda_u)\bar e_u.
\)

In the ordered coordinates
\((\bar e_{u_1},\ldots,\bar e_{u_h})\),
the \(h\) columns
\(\pi(A\ee_{s_j}),\ldots,\pi(A^h\ee_{s_j})\)
form the matrix
\(
E_j=
\big(P_{t-1}(\lambda_{u_a})\big)_{a,t=1}^h.
\)
Let \(V_j=(\lambda_{u_a}^{\,t-1})_{a,t=1}^h\)
be the Vandermonde matrix, and define
\[
T_{\ell t}=
\begin{cases}
1,&\ell\le t,\\
0,&\ell>t.
\end{cases}
\]
Then \(T\) is upper triangular with unit
diagonal and \(E_j=V_jT\). Therefore,
\begin{equation}\label{eq:vander}
\det E_j
=\det V_j\det T
=\prod_{1\le a<b\le h}
(\lambda_{u_b}-\lambda_{u_a})
\ne0.
\end{equation}
Hence, the \(h\) columns generated by the
input at \(s_j\) are linearly independent
and span all element-state directions
corresponding to \(S_j\).

Since \(S_{j_1},\ldots,S_{j_q}\) form an
exact cover, their element-state coordinate
sets are pairwise disjoint and together
contain every element of \(U\).
Thus, after a suitable ordering of the
quotient coordinates, the combined
coefficient matrix is block diagonal
with nonsingular blocks
\(E_{j_1},\ldots,E_{j_q}\).
Consequently, the selected set-state inputs
span the entire quotient:
\(
\pi\big(\im\mathcal C_{h+1}(A,E_J)\big)
=\R^n/U_D.
\)

Let \(W=\im\mathcal C_{h+1}(A,E_J)\).
Since the forced inputs generate \(U_D\),
we have \(U_D\subseteq W\). Hence,
\(
\dim W=\dim U_D+\dim\pi(W)=(h+1)M+hq=n.
\)
Therefore,
\(
\rank\mathcal C_{h+1}(A,E_J)=n.
\)
This numerical realization proves
\(
\grank\mathcal C_{h+1}(\Abar,E_J)=n,
\)
so the constructed dedicated input set
is feasible.

The construction has polynomial size
because \(h\) is fixed. The necessity and
sufficiency arguments establish
\[
\begin{aligned}
&\mathcal S\text{ contains an exact cover}\\
&\qquad\Longleftrightarrow
\exists J,\quad |J|\le M+q,\quad
\grank\mathcal C_{h+1}(\Abar,E_J)=n.
\end{aligned}
\]
Therefore, Exact Cover by \(h\)-Sets
polynomially reduces to
Problem~\ref{prob:deddec}, proving
NP-hardness for every fixed \(k\ge4\).

Together with Theorem~\ref{thm:three},
the result follows for every fixed \(k\ge3\).
\end{proof}

\begin{corollary}[The reductions realize the prescribed index exactly]
\label{cor:exactindex}
In every yes instance produced by the reductions
in Theorems~\ref{thm:three} and \ref{thm:hard},
the selected input set has controllability
index exactly \(k\), not merely at most \(k\).
\end{corollary}

\begin{proof}
For \(k=3\), \(n=3M\) and the budget is \(M\).
A two-step truncated controllability matrix
with at most \(M\) inputs has at most \(2M<n\)
columns. Hence, index two is impossible.

For \(k=h+1\ge4\), the budget is \(M+q\),
while
\(
n-h(M+q)=hq+(h+1)M-hM-hq=M>0.
\)
Thus, an \(h\)-step truncated controllability
matrix has fewer than \(n\) columns for every
admissible input set within the budget.
Since the constructed yes solution has full
row rank at step \(h+1=k\), its controllability
index is exactly \(k\).
\end{proof}

\begin{figure}[!t]
\centering
% Use the same node, input, arrow, and edge-label styles as the other figures.
\resizebox{0.97\columnwidth}{!}{%
\begin{tikzpicture}[x=1cm,y=1cm]

% Three private chains, each ending at a set state.
\foreach \j/\y in {1/2.8,2/0,3/-2.8}{
  \node[papergrayinput] (v-\j) at (-1.8,\y) {$v_{d_{\j,3}}$};
  \node[paperstate] (d-\j-3) at (0.0,\y) {$d_{\j,3}$};
  \node[paperstate] (d-\j-2) at (1.7,\y) {$d_{\j,2}$};
  \node[paperstate] (d-\j-1) at (3.4,\y) {$d_{\j,1}$};
  \node[paperstate] (s-\j) at (5.2,\y) {$s_{\j}$};

  \draw[paperarr] (v-\j)--(d-\j-3);
  \draw[paperarr]
    (d-\j-3)--node[paperedgelabel,above] {$\rho_{\j,3}$}(d-\j-2);
  \draw[paperarr]
    (d-\j-2)--node[paperedgelabel,above] {$\rho_{\j,2}$}(d-\j-1);
  \draw[paperarr]
    (d-\j-1)--node[paperedgelabel,above] {$\rho_{\j,1}$}(s-\j);
}

% Selected inputs at the two set states in the exact cover.
\node[paperblueinput] (vs1) at (5.2,4.0) {$v_{s_1}$};
\draw[paperarr] (vs1)--(s-1);
\node[paperblueinput] (vs2) at (5.2,1.2) {$v_{s_2}$};
\draw[paperarr] (vs2)--(s-2);

% Element states.
\node[paperstate] (u1) at (8.8, 3.25) {$u_1$};
\node[paperstate] (u2) at (8.8, 2.05) {$u_2$};
\node[paperstate] (u3) at (8.8, 1.05) {$u_3$};
\node[paperstate] (u4) at (8.8,-0.25) {$u_4$};
\node[paperstate] (u5) at (8.8,-1.45) {$u_5$};
\node[paperstate] (u6) at (8.8,-2.75) {$u_6$};

% Set-element incidences:
% S1={u1,u2,u3}, S2={u4,u5,u6}, S3={u1,u4,u5}.
\draw[paperarr] (s-1)--(u1);
\draw[paperarr] (s-1)--(u2);
\draw[paperarr] (s-1)--(u3);
\draw[paperarr] (s-2)--(u4);
\draw[paperarr] (s-2)--(u5);
\draw[paperarr] (s-2)--(u6);
\draw[paperarr] (s-3)--(u1);
\draw[paperarr] (s-3)--(u4);
\draw[paperarr] (s-3)--(u5);

\end{tikzpicture}%
}
\caption{The $k=4$ exact-cover instance. The gray input boxes at the
private-chain terminals represent forced inputs, while the blue input
boxes at $s_1$ and $s_2$ represent the selected inputs corresponding to
an exact cover. The chain-edge parameters are shown; self-loops are omitted.}
\label{fig:xcover-k4}
\end{figure}
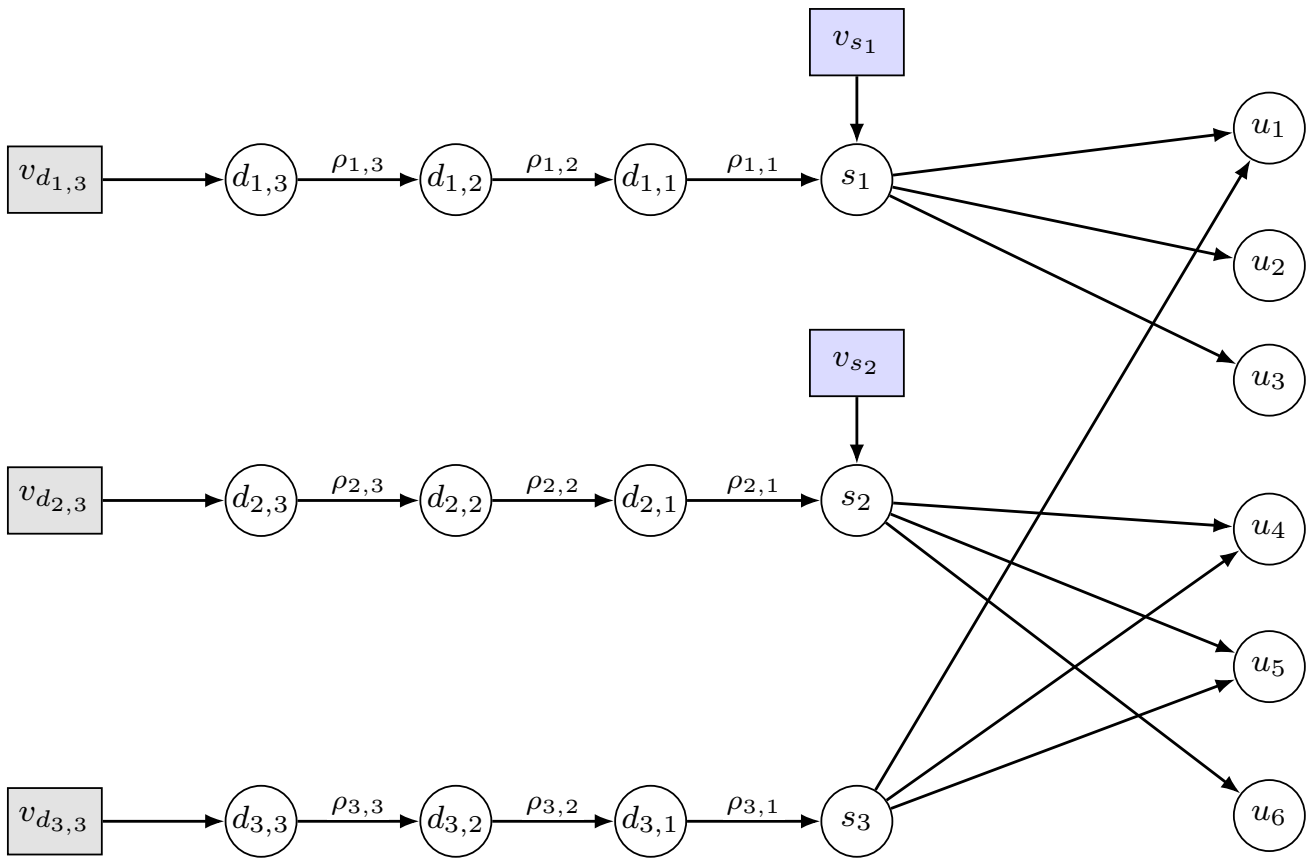

\begin{example}[An eighteen-state instance for the four-step problem]
\label{ex:xcover-k4}
Let \(U=\{u_1,\ldots,u_6\}\), with
\(
 S_1=\{u_1,u_2,u_3\},~
 S_2=\{u_4,u_5,u_6\},~
 S_3=\{u_1,u_4,u_5\}.
\)
For \(k=4\), the construction gives \(h=3\),
\(q=2\), \(M=3\), and
\(
 n=18,~ b=5.
\)
The exact cover \(\{S_1,S_2\}\) yields
\(
 J=\{d_{1,3},d_{2,3},d_{3,3},s_1,s_2\},
\)
where the first three input locations are forced.

Set every free entry of \(A\) to one, except
\(\lambda_{u_i}=i\), \(i\in[6]\).
The forced inputs span the twelve-dimensional
private-state subspace.
Modulo this subspace, the inputs at \(s_1,s_2\)
yield two \(3\times3\) element-coordinate blocks,
each with Vandermonde determinant \(2\).
Therefore,
\(
 \rank\mathcal C_4(A,E_J)=12+6=18.
\)
See Fig.~\ref{fig:xcover-k4}.
\end{example}

\begin{remark}[Relation to earlier hardness proofs]
\label{rem:hardness-gap}
The proof of \cite[Thm.~3]{Dey2021} assumes that
every feasible sensor placement admits an
output-rooted spanning forest whose trees satisfy
the prescribed size bound. This inference relies
on \cite[Lemma~1]{Dey2021} and
\cite[Cor.~1]{Pequito2017}, whose necessity is
invalidated by the counterexamples in
\cite{Zhang2026}. Thus, that argument does not
establish the claimed hardness result.
The reductions above provide an independent proof
by verifying both directions directly from the
finite-step rank condition.
\end{remark}

\subsection{A proportional index bound}\label{subsec:proportional}

The preceding results establish NP-hardness when the
controllability index bound \(k\) is fixed independently
of the state dimension \(n\). We now consider the
regime in which the bound grows linearly with \(n\),
namely \(K=\lfloor\alpha n\rfloor\), where
\(\alpha\in(0,1)\) is a fixed rational constant.
We show that the problem remains NP-hard under
this linearly growing index bound.

\begin{theorem}[Dedicated input selection with a proportional index bound]
\label{thm:proportional}
Let \(\alpha\in\Q\cap(0,1)\) be fixed. Given a state pattern
\(\Abar\in\{0,*\}^{n\times n}\) and an integer budget \(b\), deciding
whether some \(J\subseteq[n]\) satisfies
\begin{equation}\label{eq:proportionaldecision}
 |J|\le b,\qquad
 \grank\mathcal C_{\floor{\alpha n}}(\Abar,E_J)=n
\end{equation}
is NP-hard, even when every state is an admissible
actuator location, every state has an independent self-loop,
\(\grank(\Abar)=n\), and deleting self-loops leaves a directed acyclic
graph with no directed path longer than two edges. Consequently, the
corresponding minimum dedicated input selection problem is NP-hard.
\end{theorem}

\begin{proof}
Write \(\alpha=p/d\), where \(0<p<d\) are fixed coprime positive integers.
We construct a polynomial reduction from exact cover by 3-sets (X3C).

\emph{1) An equivalent padded X3C instance:}
Let an X3C instance have universe \(U_0\) of size \(3q_0\) and a family
\(\mathcal S_0\) of \(M_0\) three-element sets. Put
\(\Delta=M_0-q_0\) and choose
\begin{equation}\label{eq:prop_t}
 t=\max\left\{1,
  \ceil{\frac{q_0}{d-p}},
  \ceil{\frac{\Delta+1}{4p}}\right\}.
\end{equation}
Set \(q=(d-p)t\) and \(T=q-q_0\ge0\). Introduce \(T\) new,
pairwise disjoint three-element sets \(F_1,\ldots,F_T\), each consisting
of fresh elements appearing in no other set. Let \(U\) and
\(\mathcal S\) be the enlarged universe and family, respectively, and
write \(M=M_0+T\). Then
\(
 |U|=3q,~ M-q=\Delta.
\)
Each new element belongs only to its corresponding \(F_h\). Hence any
exact cover of \(U\) must select every \(F_h\); removing these sets
leaves an exact cover of \(U_0\). Conversely, any exact cover of
\(U_0\), together with all \(F_h\), is an exact cover of \(U\).
Thus the padding preserves the yes/no answer.

\emph{2) Construction of the state pattern:}
First prescribe the state dimension
\(
 n:=4dt.
\)
The horizon is then \emph{determined by the problem definition}:
\(
 K:=\floor{\alpha n}=\floor{(p/d)4dt}=4pt.
\)
In particular,
\(
 n=K+4q,~ K\ge4.
\)
Define the number of auxiliary leaves by
\begin{equation}\label{eq:prop_L}
 L:=K-M+q-1=4pt-\Delta-1\ge0,
\end{equation}
where the last inequality follows from \eqref{eq:prop_t}.

Construct one root state \(r\), one set state \(s_j\) for each of the
\(M\) sets \(S_j\), one element state \(u\) for each \(u\in U\), and
\(L\) auxiliary leaf states \(z_1,\ldots,z_L\). Give every state an
independent self-loop. The only other directed edges are
\begin{equation}\label{eq:prop_edges}
 r\to s_j~(j\in[M]),\quad
 r\to z_\ell~(\ell\in[L]),\quad
 s_j\to u~(u\in S_j).
\end{equation}
There are exactly
\(1+M+3q+L=K+4q=n\) states.
Denote by \(\lambda_v\) the self-loop weight at state \(v\).
Set the input budget
\(
 b:=q+1.
\)
After removing self-loops, the state digraph is acyclic,
and every directed path has at most two edges.
The independent self-loop parameters imply
\(\grank(\Abar)=n\).

\emph{3) Necessity:}
Suppose some \(J\) with \(|J|\le q+1\) satisfies
\(\grank\mathcal C_K(\Abar,E_J)=n\).
Since no other state has an edge into \(r\), the root row of
\(\mathcal C_K(A,E_J)\) is zero unless \(r\in J\).
Thus, \(r\in J\).

Let \(a\) be the number of selected set states and \(c\) the number
of selected element or auxiliary-leaf states.
The input budget gives \(a+c\le q\).

The root input contributes at most \(K\) independent columns.
For each set \(S_j\), define
\(V_j=\spanop\{\ee_{s_j},\ee_u:u\in S_j\}\).
By the construction, the only non-self-loop edges
leaving \(s_j\) point to the elements in \(S_j\),
while each element state has only its self-loop.
Thus, for any numerical realization,
\[
A\ee_{s_j}
=\lambda_{s_j}\ee_{s_j}
+\sum_{u\in S_j}\alpha_{uj}\ee_u,
\quad
A\ee_u=\lambda_u\ee_u,\quad u\in S_j,
\]
where \(\alpha_{uj}\) denotes the weight of the edge
\(s_j\to u\).
Consequently, \(AV_j\subseteq V_j\), and
\(\dim V_j=4\). Hence, an input at
\(s_j\) contributes at most four independent directions.
An input at an element or auxiliary-leaf state contributes at
most one direction, since such a state has only its self-loop.
Therefore, for every numerical realization,
\begin{equation}\label{eq:prop_necessary_bound}
\begin{aligned}
\rank\mathcal C_K(A,E_J)
&\le K+4a+c\le K+4(q-c)+c\\
&=K+4q-3c=n-3c.
\end{aligned}
\end{equation}
Full generic rank requires \(c=0\). Moreover, \(a\le q\) and
\(n=K+4q\) force \(a=q\). Consequently, every feasible input set
within the budget must have the form
\begin{equation}\label{eq:prop_forced_J}
J=\{r\}\cup\{s_j:j\in I\},
\qquad |I|=q,
\end{equation}
where $I\subseteq[M]$ indexes the selected set states.

Let \(U_I=\bigcup_{j\in I}S_j\).
All columns generated by the selected set-state inputs are
supported only on the \(q\) selected set states and the elements
in \(U_I\). Thus, they lie in a coordinate subspace of dimension
\(q+|U_I|\). Together with the at most \(K\) independent columns
from the root input, this gives
\(
n\le K+q+|U_I|.
\)
Using \(n=K+4q\), we obtain \(|U_I|\ge3q\).
Since \(|U|=3q\), necessarily \(U_I=U\).
As \(I\) contains exactly \(q\) sets, each of cardinality three,
these sets must be pairwise disjoint. Hence, they form an exact
cover of \(U\).

\smallskip
\emph{4) Sufficiency:}
Conversely, suppose \(\{S_j:j\in I\}\) is an exact cover of \(U\),
with \(|I|=q\), and choose \(J\) as in \eqref{eq:prop_forced_J}.
We construct a numerical realization for which
\(\mathcal C_K(A,E_J)\) has full row rank.
Set every non-self-loop edge weight to one and choose all
self-loop weights as pairwise distinct nonzero real numbers.

We first establish a determinant identity that will be used
for both the selected set states and the root input.
Consider a rooted star with one root and \(h\) leaves, whose
state matrix and input vector are
\[
F=
\begin{pmatrix}
\lambda_0&0&\cdots&0\\
\gamma_1&\mu_1&&0\\
\vdots&&\ddots&\\
\gamma_h&0&&\mu_h
\end{pmatrix},
\qquad b=\ee_1.
\]
For \(t\ge1\), the first coordinate of \(F^tb\)
is \(\lambda_0^t\), while the \((i+1)\)th coordinate,
corresponding to the \(i\)th leaf, is
\(
(F^tb)_{i+1}
=\gamma_i\sum_{a=0}^{t-1}
\mu_i^{t-1-a}\lambda_0^a,
~ i=1,\ldots,h.
\)
Define
\(
p_{t-1}(x)=\sum_{a=0}^{t-1}x^{t-1-a}\lambda_0^a.
\)
Then \(p_{t-1}\) is a monic polynomial of degree \(t-1\).

Expanding \([b,Fb,\ldots,F^hb]\) along its first
column gives
\[
\begin{aligned}
\det[b,Fb,\ldots,F^hb]
&=\left(\prod_{i=1}^h\gamma_i\right)
\det\big(p_{t-1}(\mu_i)\big)_{i,t=1}^h.
\end{aligned}
\]

To evaluate the latter determinant, define the
Vandermonde matrix
\(V=(\mu_i^{t-1})_{i,t=1}^h\) and the upper
triangular matrix \(T\in\mathbb R^{h\times h}\) by
\[
T_{r,t}=
\begin{cases}
\lambda_0^{t-r},&r\le t,\\
0,&r>t.
\end{cases}
\]
By the definition of \(p_{t-1}\),
\(
\big(p_{t-1}(\mu_i)\big)_{i,t=1}^h=VT.
\)
Since \(T\) has unit diagonal, \(\det T=1\).
Consequently,
\begin{equation}\label{eq:prop_star_det}
\begin{aligned}
\det[b,Fb,\ldots,F^hb]
&=\left(\prod_{i=1}^h\gamma_i\right)
\det V\\
&=\left(\prod_{i=1}^h\gamma_i\right)
\prod_{1\le i<j\le h}(\mu_j-\mu_i).
\end{aligned}
\end{equation}

For each \(j\in I\), write
\(S_j=\{u_{j,1},u_{j,2},u_{j,3}\}\) and define
\(W_j=\spanop\{\ee_{s_j},\ee_{u_{j,1}},
\ee_{u_{j,2}},\ee_{u_{j,3}}\}\).
In the indicated coordinate basis, the restriction of \(A\) to
\(W_j\) is
\[
A_j=
\begin{pmatrix}
\lambda_{s_j}&0&0&0\\
1&\lambda_{u_{j,1}}&0&0\\
1&0&\lambda_{u_{j,2}}&0\\
1&0&0&\lambda_{u_{j,3}}
\end{pmatrix}.
\]
Let \(C_j=[\ee_1,A_j\ee_1,A_j^2\ee_1,A_j^3\ee_1]\)
be the corresponding \(4\times4\) local controllability matrix.
Applying \eqref{eq:prop_star_det} with \(h=3\),
\(\gamma_i=1\), and \(\mu_i=\lambda_{u_{j,i}}\), we obtain
\begin{equation}\label{eq:prop_local_det}
\det C_j
=\prod_{1\le a<b\le3}
(\lambda_{u_{j,b}}-\lambda_{u_{j,a}})
\ne0.
\end{equation}
Thus, the first four columns generated by the input at \(s_j\)
are linearly independent and span \(W_j\).

Since the selected sets are pairwise disjoint, the subspaces
\(W_j\), \(j\in I\), use disjoint sets of coordinate vectors.
Consequently,
\begin{equation}\label{eq:prop_W}
\begin{aligned}
 W&=\spanop\bigl(
 \{\ee_{s_j}:j\in I\}
 \cup\{\ee_u:u\in U\}\bigr),\\
 &\dim W=4q.
\end{aligned}
\end{equation}
Moreover, each \(W_j\) is \(A\)-invariant, so \(AW\subseteq W\).

Now consider the quotient \(Q=\R^n/W\), with natural projection
\(\pi(x)=x+W\).
A basis of \(Q\) consists of the cosets of the root state,
the \(M-q\) unselected set states, and the \(L\) auxiliary leaves.
Therefore,
\(
\dim Q=1+(M-q)+L=K.
\)
Since \(AW\subseteq W\), the induced map
\(\widetilde A\pi(x)=\pi(Ax)\) is well-defined on \(Q\).

Order the quotient basis with the root first, followed by the
unselected set states and auxiliary leaves.
The selected set-state and element-state directions vanish
under \(\pi\). In particular, the edges from an unselected
set state to its element states disappear in the quotient.
Thus, the root is connected to each of the remaining \(K-1\)
coordinates with weight one, and each such coordinate retains
only its self-loop. Hence, the induced matrix and root input
have the form
\begin{equation}\label{eq:prop_quotient_matrix}
F_Q=
\begin{pmatrix}
\lambda_r&0&\cdots&0\\
1&\mu_1&&0\\
\vdots&&\ddots&\\
1&0&&\mu_{K-1}
\end{pmatrix},
\qquad b_Q=\ee_1.
\end{equation}
Here, the \(\mu_i\) are the distinct self-loop parameters
of the unselected set states and auxiliary leaves.

Applying \eqref{eq:prop_star_det} again, now with
\(h=K-1\) and \(\gamma_i=1\), gives
\begin{equation}\label{eq:prop_root_det}
\begin{aligned}
\det[b_Q,F_Qb_Q,\ldots,F_Q^{K-1}b_Q]
&=\prod_{1\le i<j\le K-1}(\mu_j-\mu_i)\ne0.
\end{aligned}
\end{equation}
Therefore, the first \(K\) columns generated by the root input
project onto a basis of the quotient space \(Q\).

It remains to verify that these local and quotient rank
conditions imply full row rank of the original truncated
controllability matrix. Select the first four columns generated
by each of the \(q\) set-state inputs and the first \(K\) columns
generated by the root input. This gives \(4q+K=n\) columns,
all belonging to \(\mathcal C_K(A,E_J)\), since \(K\ge4\).

Order the selected columns with the set-state input columns
first and the root input columns last. Also order the state
coordinates with those of \(W_j\), \(j\in I\) first and the
quotient coordinates last. Because each \(W_j\) is
\(A\)-invariant, all columns generated by its set-state input
remain in \(W_j\). Thus, the selected \(n\times n\) submatrix
has the form
\begin{equation}\label{eq:prop_big_minor}
\begin{pmatrix}
\diag(C_j:j\in I)&X\\
0&C_Q
\end{pmatrix},
\end{equation}
where \(C_Q=[b_Q,F_Qb_Q,\ldots,F_Q^{K-1}b_Q]\), and \(X\)
contains the components of the root-input columns along \(W\).

The lower-left zero block follows because the set-state input
columns lie entirely in \(W\). The upper-left block is
\(\diag(C_j:j\in I)\) because the subspaces \(W_j\) have
disjoint coordinate supports. The lower-right block is $C_Q$: the coordinate
vector of $\pi(A^t\ee_r)$ in the chosen quotient
basis is $F_Q^t b_Q$, for $0\le t\le K-1$.
The block $X$ need not vanish.

By the block triangular determinant formula,
\[
\begin{aligned}
&\det\begin{pmatrix}
\diag(C_j:j\in I)&X\\
0&C_Q
\end{pmatrix}\\
&=\det\big(\diag(C_j:j\in I)\big)\det(C_Q)\\
&=\left(\prod_{j\in I}\det C_j\right)\det C_Q\ne0,
\end{aligned}
\]
where the last inequality follows from
\eqref{eq:prop_local_det} and \eqref{eq:prop_root_det}.
Hence, \(\rank\mathcal C_K(A,E_J)=n\).
Since this numerical realization respects the prescribed
pattern, we conclude that
\(\grank\mathcal C_K(\Abar,E_J)=n\).
Thus, the constructed dedicated input set is feasible.

Since \(p\) and \(d\) are fixed, the value of \(t\) in
\eqref{eq:prop_t} is polynomially bounded in the size of the
original X3C instance.
The padded instance and the constructed state pattern
therefore have polynomial size.
The necessity and sufficiency arguments establish
\[
\begin{aligned}
&\mathcal S\text{ contains an exact cover}\\
&\qquad\Longleftrightarrow
\exists J,\quad |J|\le q+1,\quad
\grank\mathcal C_K(\Abar,E_J)=n.
\end{aligned}
\]
Therefore, X3C polynomially reduces to the dedicated input
selection problem with \(K=\floor{\alpha n}\), proving
NP-hardness for every fixed rational \(\alpha\in(0,1)\).
\end{proof}

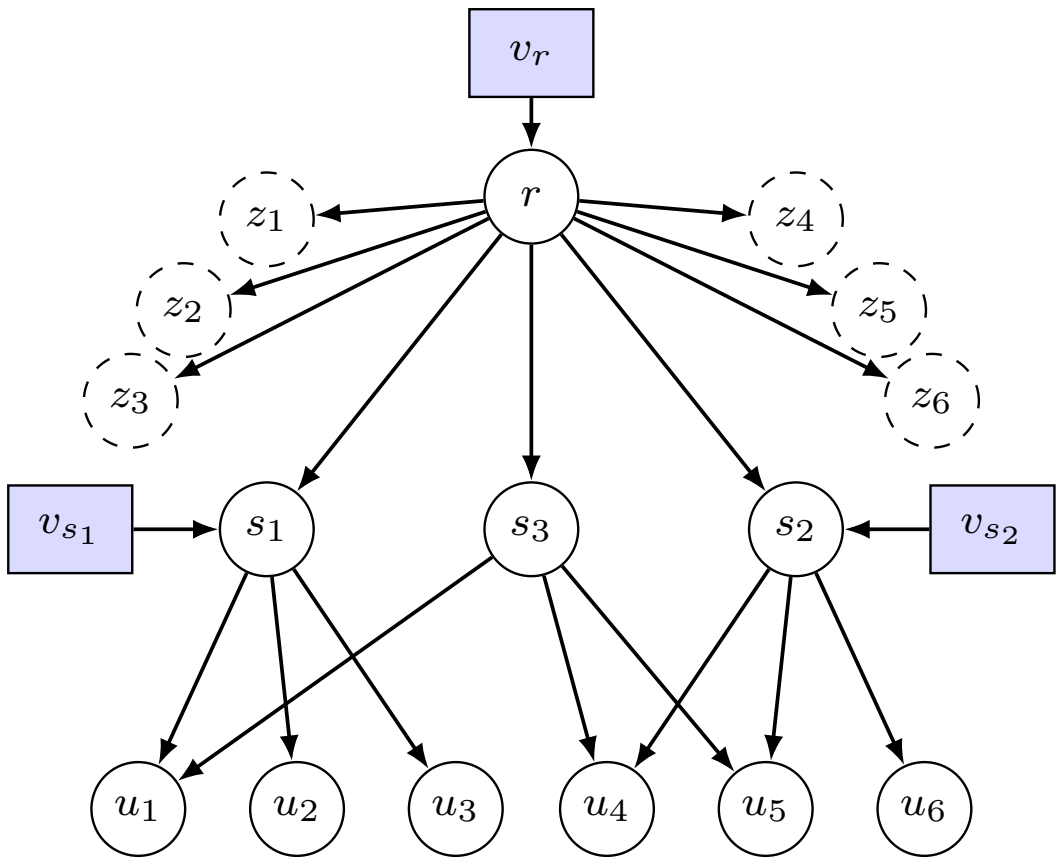
\begin{figure}[!t]
\centering
\begin{tikzpicture}[
  x=1cm,y=1cm
]

% Input at the root.
\node[paperblueinput] (vr) at (0,4.65) {$v_r$};
\node[paperstate] (r) at (0,3.70) {$r$};
\draw[paperarr] (vr)--(r);

% Six auxiliary leaves.
\node[paperleaf] (z1) at (-1.75,3.55) {$z_1$};
\node[paperleaf] (z2) at (-2.30,2.95) {$z_2$};
\node[paperleaf] (z3) at (-2.65,2.35) {$z_3$};
\node[paperleaf] (z4) at ( 1.75,3.55) {$z_4$};
\node[paperleaf] (z5) at ( 2.30,2.95) {$z_5$};
\node[paperleaf] (z6) at ( 2.65,2.35) {$z_6$};

\foreach \i in {1,...,6}{
  \draw[paperarr] (r)--(z\i);
}

% Set-state layer.
\node[paperstate] (s1) at (-1.75,1.5) {$s_1$};
\node[paperstate] (s3) at ( 0.00,1.5) {$s_3$};
\node[paperstate] (s2) at ( 1.75,1.5) {$s_2$};

\node[paperblueinput] (vs1) at (-3.05,1.5) {$v_{s_1}$};
\node[paperblueinput] (vs2) at ( 3.05,1.5) {$v_{s_2}$};

\draw[paperarr] (vs1)--(s1);
\draw[paperarr] (vs2)--(s2);

\draw[paperarr] (r)--(s1);
\draw[paperarr] (r)--(s3);
\draw[paperarr] (r)--(s2);

% Element-state layer.
\node[paperstate] (u1) at (-2.60,-0.35) {$u_1$};
\node[paperstate] (u2) at (-1.55,-0.35) {$u_2$};
\node[paperstate] (u3) at (-0.50,-0.35) {$u_3$};
\node[paperstate] (u4) at ( 0.50,-0.35) {$u_4$};
\node[paperstate] (u5) at ( 1.55,-0.35) {$u_5$};
\node[paperstate] (u6) at ( 2.60,-0.35) {$u_6$};

% Incidences:
% S1={u1,u2,u3}, S2={u4,u5,u6}, S3={u1,u4,u5}.

\draw[paperarr] (s1)--(u1);
\draw[paperarr] (s1)--(u2);
\draw[paperarr] (s1)--(u3);

\draw[paperarr] (s2)--(u4);
\draw[paperarr] (s2)--(u5);
\draw[paperarr] (s2)--(u6);

\draw[paperarr] (s3)--(u1);
\draw[paperarr] (s3)--(u4);
\draw[paperarr] (s3)--(u5);

\end{tikzpicture}

\caption{The proportional-index instance with $\alpha=1/2$ and $K=8$.
Three set states are connected to their respective triples; the six
dashed leaves are linked directly to the root. Blue input boxes
indicate $J=\{r,s_1,s_2\}$. All self-loops are omitted.}

\label{fig:proportional-instance}
\end{figure}

\begin{example}[A sixteen-state instance with a proportional index bound]
\label{ex:proportional-alpha}
Use the set family in Example~\ref{ex:xcover-k4}
with \(\alpha=1/2\).
The construction gives
\(
 n=16,~ K=\floor{\alpha n}=8,~
 L=6,~ b=3.
\)
The exact cover \(\{S_1,S_2\}\) yields
\(J=\{r,s_1,s_2\}\), as shown in
Fig.~\ref{fig:proportional-instance}.

Set all non-self-loop edge weights to one and
assign pairwise distinct nonzero self-loop values.
The inputs at \(s_1,s_2\) span an eight-dimensional
\(A\)-invariant subspace \(W\).
In the quotient \(\R^{16}/W\), the root input
generates eight independent directions by
\eqref{eq:prop_star_det}.
Consequently,
\(
 \rank\mathcal C_8(A,E_J)=8+8=16.
\)
\end{example}

% =====================================================
% Figure 1: Proportional-index instance
% =====================================================

\begin{remark}[Complexity implication]\label{rem:proportional}
Theorem~\ref{thm:proportional} is not implied by NP-hardness
for a fixed \(k\ge3\). Thus, allowing a number of steps
proportional to \(n\) does not remove the combinatorial difficulty of
dedicated actuator placement. This contrasts with the explicit
optimum for freely designed non-dedicated channels in
Theorem~\ref{thm:free} and with the standard polynomial-time
unconstrained dedicated-input problem. 
\end{remark}

\section{Conclusion}\label{sec:conclusion}
This paper studied minimum input design under a
prescribed structural controllability index bound.
For freely designed non-dedicated inputs, we established
the exact minimum number of channels,
\(
 m^\star
 =\max\left\{n-\grank(\Abar),\ceil{n/k}\right\}.
\)
We also developed an explicit numerical construction
requiring polynomially many exact rational arithmetic
operations. Separately, we proved that a channel-optimal
pattern with at most \(n\) input-state connections exists.

For dedicated inputs, the cases \(k=1,2\) are
polynomially solvable, with the two-step optimum
characterized by a maximum matching in an undirected
graph. For every fixed \(k\ge3\), we established
NP-hardness through direct reductions from
three-dimensional matching and exact cover.
NP-hardness also holds for
\(k=\floor{\alpha n}\), for every fixed rational
\(\alpha\in(0,1)\).
These reductions are based directly on the finite-step
rank condition and show that dedicated input selection
remains computationally difficult under both fixed
and linearly growing index bounds.

Further work may address the bit complexity of the
explicit numerical construction and the efficient
construction of channel-optimal patterns satisfying
the \(n\)-connection bound.
Extensions to symmetric state parameters and restricted
input-state connections also warrant investigation.

\bibliographystyle{IEEEtran}
\bibliography{references_1}
\vskip 0pt plus -1fil
\begin{IEEEbiography}
[{\includegraphics[
  width=1in,
  height=1.25in,
  keepaspectratio
]{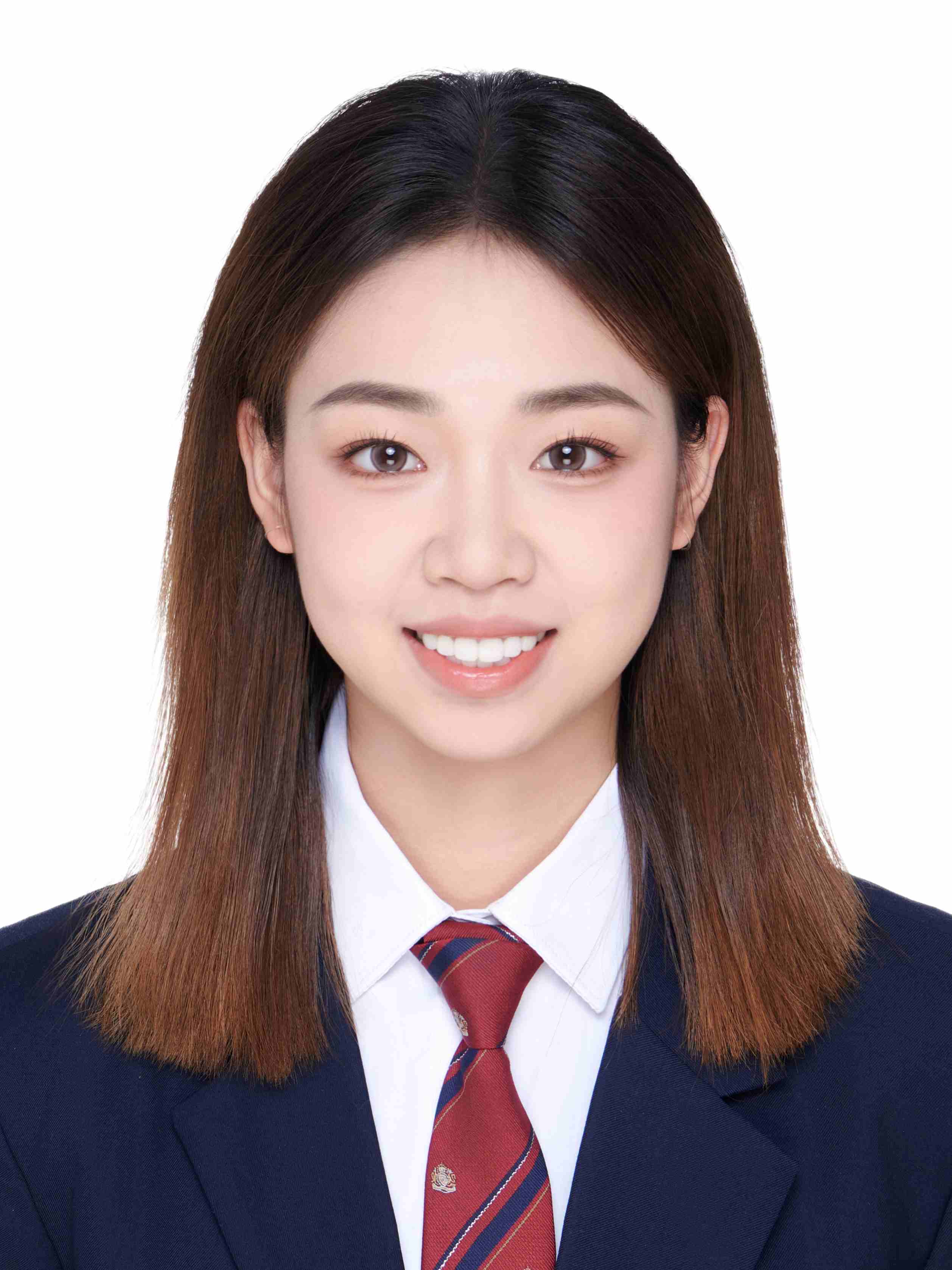}}]
{Yutong Han}
received the B.S. degree in mathematics and applied
mathematics from Beijing Institute of Technology,
Beijing, China. She is currently pursuing the Ph.D.
degree in control science and engineering with the
School of Automation, Beijing Institute of Technology,
Beijing, China.

Her research interests include structural systems
theory and network systems.
\end{IEEEbiography}
\vskip 0pt plus -1fil

\begin{IEEEbiography}
[{\includegraphics[
  width=1in,
  height=1.25in,
  keepaspectratio
]{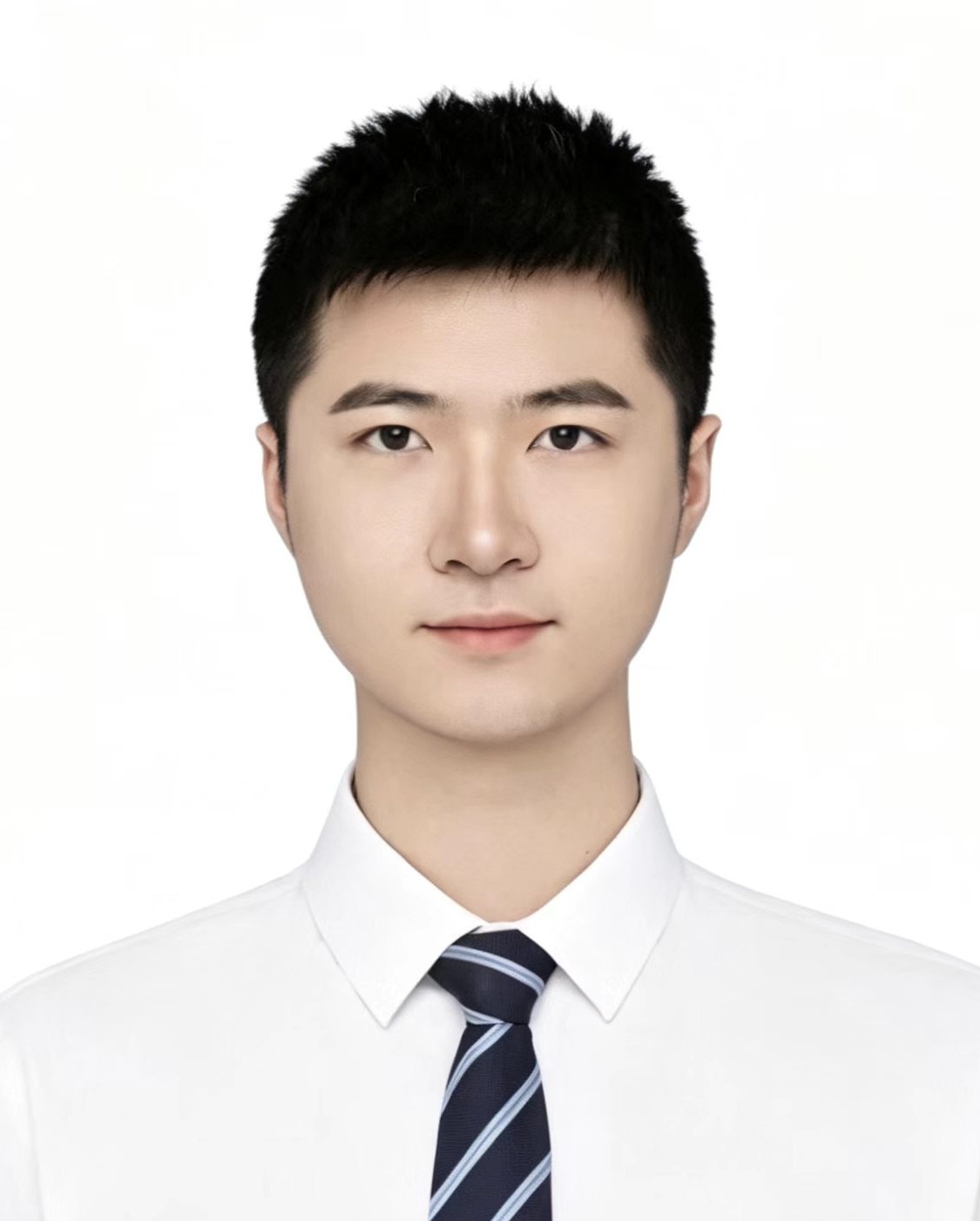}}]
{Ranbo Cheng}
received the B.Eng. degree in automation in 2023 and the
M.S. degree in control science and engineering in 2026,
both from Beijing Institute of Technology, Beijing, China.

His research interests include the analysis and control of networked systems, structural controllability, and optimal input design for complex networks.
\end{IEEEbiography}
\vskip 0pt plus -1fil

\begin{IEEEbiography}
[{\includegraphics[
  width=1in,
  height=1.25in,
  keepaspectratio
]{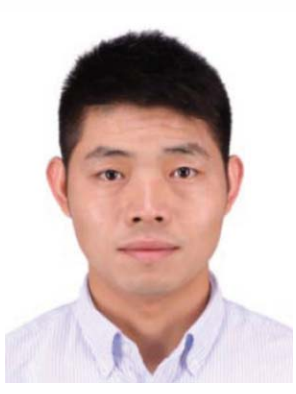}}]{Yuan Zhang}
(Senior Member, IEEE) received the B.S. degree in control science
and engineering from Tongji University, Shanghai, China,
in 2014, and the Ph.D. degree in control science and
engineering from Tsinghua University, Beijing, China,
in 2019. Since 2019, he has been with Beijing Institute of
Technology, Beijing, China, where he is currently
an Associate Professor. He was a Visiting
Research Fellow at the University of Western Australia,
Perth, Australia, in 2024. His research interests include
the analysis, control, and optimization of network systems,
and data-driven analysis.

Dr. Zhang received the Excellent Doctoral Dissertation
Award from Tsinghua University and was selected for the
China Postdoctoral Innovative Talent Support Program
in 2020. He is a member of the IEEE CSS Conference Editorial Board. 
\end{IEEEbiography}

\end{document}